\documentclass[a4paper]{amsart}
\usepackage{amssymb,amsfonts}
\usepackage{mathrsfs}
\usepackage{tikz}
\usepackage{xcolor}   
\usepackage{tikz-cd}
\usetikzlibrary{positioning}
\usepackage{aliascnt}
\usepackage{hyperref}
\usepackage{mathtools}
\hypersetup{
    colorlinks=true, 
    linktoc=all,     
    citecolor=black,
    filecolor=black,
    linkcolor=black, 
    urlcolor=black
}
\usepackage{cleveref}
\usetikzlibrary{arrows}

\newtheorem{thm}{Theorem}[section]
\newaliascnt{cor}{thm}
\newtheorem{cor}[cor]{Corollary}
\aliascntresetthe{cor}
\newaliascnt{prop}{thm}
\newtheorem{prop}[prop]{Proposition}
\aliascntresetthe{prop}
\newaliascnt{lem}{thm}
\newtheorem{lem}[lem]{Lemma}
\aliascntresetthe{lem}
\newaliascnt{conj}{thm}

\aliascntresetthe{conj}
\newaliascnt{quest}{thm}
\newtheorem{quest}[quest]{Question}
\aliascntresetthe{quest}
\newaliascnt{claim}{thm}

\aliascntresetthe{claim}
\newaliascnt{problem}{thm}

\aliascntresetthe{problem}
\newtheorem*{openproblem*}{Problem}
\newtheorem*{quest*}{Question}
\newtheorem*{problem*}{Problem}
\newtheorem*{claim*}{Claim}

\theoremstyle{definition}
\newaliascnt{defn}{thm}
\newtheorem{defn}[defn]{Definition}
\aliascntresetthe{defn}
\newaliascnt{defns}{thm}

\aliascntresetthe{defns}
\newaliascnt{con}{thm}

\aliascntresetthe{con}
\newaliascnt{exmp}{thm}

\aliascntresetthe{exmp}
\newaliascnt{exmps}{thm}

\aliascntresetthe{exmps}
\newaliascnt{notn}{thm}

\aliascntresetthe{notn}
\newaliascnt{notns}{thm}

\aliascntresetthe{notns}
\newaliascnt{conv}{thm}

\aliascntresetthe{conv}
\newaliascnt{addm}{thm}

\aliascntresetthe{addm}
\newaliascnt{exer}{thm}

\aliascntresetthe{exer}

\newtheorem{hyp}{Hypothesis}

\theoremstyle{remark}
\newaliascnt{rem}{thm}
\newtheorem{rem}[rem]{Remark}
\aliascntresetthe{rem}
\newaliascnt{rems}{thm}

\aliascntresetthe{rems}
\newaliascnt{warn}{thm}

\aliascntresetthe{warn}
\newaliascnt{sch}{thm}

\aliascntresetthe{sch}
\newaliascnt{obs}{thm}

\aliascntresetthe{obs}

\crefname{thm}{theorem}{theorems}
\Crefname{thm}{Theorem}{Theorems}
\crefname{prop}{proposition}{propositions}
\Crefname{prop}{Proposition}{Propositions}
\crefname{lem}{lemma}{lemmas}
\Crefname{lem}{Lemma}{Lemmas}
\crefname{cor}{corollary}{corollaries}
\Crefname{cor}{Corollary}{Corollaries}
\crefname{defn}{definition}{definitions}
\Crefname{defn}{Definition}{Definitions}
\crefname{rem}{remark}{remarks}
\Crefname{rem}{Remark}{Remarks}
\crefname{hyp}{hypothesis}{hypotheses}
\Crefname{hyp}{Hypothesis}{Hypotheses}

\newcommand{\bC}{\mathbf{C}}

\newcommand{\bR}{\mathbf{R}}
\newcommand{\bS}{\mathbf{S}}

\newcommand\Diff{\mathrm{Diff}}
\newcommand\Homeo{\mathrm{Homeo}}

\newcommand\BDiff{\mathrm{BDiff}}

\newcommand\BdDiff{\mathrm{BDiff}^{\delta}}
\newcommand\Emb{\mathrm{Emb}}

\newcommand\Th{\mathrm{Th}}
\newcommand\colim{\operatorname*{colim}}

\newcommand{\hcoker}{/\!\!/}

\newcommand{\GV}{\mathscr{GV}}
\newcommand{\Euler}{\mathscr{E}}

\newcommand{\GL}{\operatorname{GL}}

\newcommand{\FrGL}{\operatorname{Fr}^{\GL}}
\newcommand{\Vect}{\operatorname{Vect}}
\newcommand{\pt}{\mathrm{pt}}

\DeclareMathOperator{\Sing}{Sing}
\DeclareMathOperator{\Map}{Map}

\addtocontents{toc}{\protect\setcounter{tocdepth}{1}}
\title[The van Est isomorphism as homotopy descent]{The van Est isomorphism for diffeomorphism groups as homotopy descent}
\author{Sam Nariman}
\address{Department of Mathematics, Purdue University, 150 N. University Street, West Lafayette, IN 47907-2067}
\email{snariman@purdue.edu}

\begin{document}

\begin{abstract}
In this paper, we revisit van Est's theorem for the continuous cohomology of Lie groups without assuming the existence of maximal compact subgroups to treat the infinite-dimensional case of diffeomorphism groups. For a Lie group $G$ satisfying suitable analytic hypotheses and with Lie algebra $\mathfrak{g}$, we define a natural homotopy-coherent local system over $BG$ whose fiber is isomorphic to the Chevalley--Eilenberg cochains $C^*_{\mathrm{CE}}(\mathfrak g)$, and whose derived global sections recover the continuous cohomology of $G$ as a graded real vector space.

Bott stated a belief of his and Haefliger that, for a closed manifold $M$, the ``smooth'' cohomology of $\Diff(M)$ should be isomorphic to the cohomology of the homotopy quotient of a certain section space by the action of $\Diff(M)$. In this paper, we prove the corresponding isomorphism of graded real vector spaces and explore its consequences. As an application, one can use our main theorem to compute the stable continuous Betti numbers of orientation-preserving surface diffeomorphism groups and the stable kernel of the comparison from the cohomology of the topological diffeomorphism group. In connection with Kotschick and Morita's problem asking whether $\kappa_2$ is nontrivial for flat surface bundles, we show that it is a nontrivial class in the continuous cohomology of $\Diff_+(\Sigma_g)$ for a closed oriented surface of genus $g\geq 7$.
\end{abstract}

\maketitle

\setcounter{tocdepth}{1}
\tableofcontents

\section{Introduction}
Let $M$ be a smooth closed manifold, and let $\Diff(M)$ denote the group of smooth diffeomorphisms equipped with its Whitney topology, and let $\Diff^{\delta}(M)$ be the same group with the discrete topology. Calculating the group cohomology of $\Diff^{\delta}(M)$ is related to invariants of foliated bundles. However, complete calculations are notoriously difficult, even in degree two for the discrete group $\Diff_+^\delta(\bS^1)$. But if we restrict to ``continuous" invariants of foliated bundles, we can consider another cohomology theory, which is easier to calculate for finite-dimensional Lie groups: {\em continuous group cohomology}.

The group $\Diff(M)$ is an infinite-dimensional Lie group. For a topological group $G$, we write $C^*_{\mathrm{cts}}(G;\bR)$ for the  continuous cochains on the simplicial bar construction $\mathrm B_\bullet G$, whose space of $q$-simplices is $G^q$. Thus a $q$-cochain is a continuous function $G^q\to\bR$, with the usual group cohomology differential.  We write $H^*_{\mathrm{cts}}(G;\bR)$ for the cohomology of this complex. The inclusion of continuous into all cochains induces the comparison to $H^*(BG^\delta;\bR)$. For the Lie groups considered in this paper we shall construct a comparison from $H^*(BG;\bR)$ to $H^*_{\mathrm{cts}}(G;\bR)$ whose composite with this map is the usual pullback along $BG^\delta\to BG$.

For finite-dimensional real Lie groups with finitely many components, the continuous cohomology is easier to compute because of van Est's isomorphism (\cite{MR59285}) with the relative Lie algebra cohomology. For general diffeomorphism groups there is no corresponding description of continuous group cohomology in terms of the Lie algebra cohomology of vector fields relative to a maximal compact subgroup. Brooks and Trauber in \cite{MR0503760} relate the smooth group cohomology of the identity component, $\Diff_0(M)$, to the invariant forms on the space of Riemannian metrics, which plays the role of the contractible homogeneous space. However, it is hard to use it to compute the continuous cohomology of diffeomorphism groups.

But in special cases, where ``maximal'' compact subgroups exist, like $\Diff_+(\bS^1)$, Haefliger observed (\cite[p.~44]{MR660658}) that a van Est type isomorphism similar to the classical case holds, and we have
\begin{equation*}
H^*_{\mathrm{cts}}(\Diff_+(\bS^1))\cong H^*_{\mathrm{GF}}(\textnormal{Vect}(\bS^1); \textnormal{SO}_2(\bR)),
\end{equation*}
where the right-hand side is the continuous Lie algebra cohomology (known as Gelfand--Fuks cohomology \cite{MR266195}) of $\textnormal{Vect}(\bS^1)$ relative to the ``maximal compact'' subgroup $\textnormal{SO}_2(\bR)\subset \Diff_+(\bS^1)$. This relative Lie algebra cohomology can be explicitly calculated, as Haefliger did, and is isomorphic to
\[\bR[\Euler, \GV] \big/ (\Euler \cdot \GV = 0),
\] where $\GV$ is the continuous Godbillon--Vey class, whose image in $H^2(\Diff_+^\delta(\bS^1);\bR)$ is obtained by integrating the Godbillon--Vey class of the codimension-one foliation on a foliated $\bS^1$-bundle along the fiber.

Haefliger and Bott proposed in the 1970s an analogue of the van Est isomorphism for diffeomorphism groups. To state their proposal, we first recall some background.

Let $\Vect(M)$ denote the Lie algebra of all smooth vector fields on a manifold $M$, with its smooth compact-open topology. Let $C^*_{\mathrm{GF}}(\Vect(M))$ denote the Gelfand--Fuks cochains, i.e., the continuous Chevalley--Eilenberg cochains of this topological Lie algebra. Gelfand and Fuks (\cite{MR266195}) calculated the continuous cohomology of the Lie algebra $W_n$ of formal vector fields in $n$ variables. By the theorem of Fuks on Taylor expansion (see \cite[Theorem~1.5.2]{MR4536901}), this is also the continuous cohomology of $\Vect(\bR^n)$. It is {\it non-canonically} isomorphic to the real cohomology of a space $Y_n$ that can be constructed as follows. Let \(\mathrm B\mathrm{GL}_n(\bC)=\operatorname{Gr}_n(\bC^\infty)\), equipped with its standard Schubert CW decomposition. Define $Y_n$ to be the pullback of $\mathrm E\mathrm{GL}_n(\bC)$ over the $2n$-skeleton of $\operatorname{Gr}_n(\bC^\infty)$.
 Since the Schubert cells are even-dimensional, this is also the pullback over the $(2n+1)$-skeleton; it follows from the homotopy fiber sequence that $Y_n$ is $2n$-connected. We use its natural right $\mathrm{GL}_n(\bC)$-action as a left action by $g\cdot y=yg^{-1}$ and restrict to $\mathrm{GL}_n(\bR)$.

   To calculate the continuous Lie algebra cohomology of vector fields on
a closed $n$-manifold $M$, consider the bundle
\[
    \FrGL(M)\times_{\mathrm{GL}_n(\bR)}Y_n\longrightarrow M,
\]
where $\FrGL(M)$ is the principal $\mathrm{GL}_n(\bR)$-bundle of all
frames. Let $\mathcal S(M)$ denote the space of sections of this bundle.
We have the following theorem (see \cite{MR645730,MR448367}).

\begin{thm}[Bott--Segal and Haefliger]\label{Bott-Segal}
Let $M$ be a closed manifold. There is an isomorphism
\[
    H^*_{\mathrm{GF}}(\textnormal{Vect}(M))
    \cong H^*(\mathcal S(M);\bR).
\]
\end{thm}
For a more modern proof of this theorem, in which the local-to-global
principle is formulated in the language of factorization algebras,
see \cite{MR4536901}.

The group $\Diff(M)$ acts naturally on $\mathcal S(M)$.
Our main theorem identifies the continuous cohomology of $\Diff(M)$
with the real cohomology of the corresponding homotopy quotient.

\begin{thm}[Main theorem]\label{thm:main-zigzag}
Let $M$ be a closed $n$-manifold.  There is an isomorphism of graded real vector spaces
\[
    H^*_{\mathrm{cts}}(\Diff(M);\bR)
    \cong
    H^*\!\left(\mathcal S(M)\hcoker\Diff(M);\bR\right).
\]
\end{thm}

The same comparison holds for open subgroups of $\Diff(M)$, in particular for the group $\Diff_+(M)$ of orientation-preserving diffeomorphisms when $M$ is oriented.  We do not assert that the isomorphism in \Cref{thm:main-zigzag} preserves cup products although it seems likely and we shall see in the proof where we drop the multiplicative equivalence of cochains. It does, however, identify the comparison map from $H^*(B\Diff(M);\bR)$ with pullback along the Borel projection.

Bott expressed this expectation for smooth group cohomology in \cite[p.~217]{MR488080}; it can be thought of as an analogue of van Est for diffeomorphism groups.
Using smooth cochains, one can similarly define {\em smooth group cohomology} for $G$. In many cases, the continuous group cohomology and the smooth group cohomology are isomorphic; in particular, for the main case of interest in this paper, i.e., $G=\Diff(M)$, they are isomorphic (see Remark 4.4 in \cite{MR1317127}). So from now on we shall only consider the continuous group cohomology.

To prove this statement, we shall revisit the classical van Est isomorphism which might be of independent interest. For finite-dimensional Lie groups, the bottom row of the simplicial de Rham complex of Bott--Shulman--Stasheff (\cite{BottShulmanStasheff1976}) consists of smooth group cochains, and projection to this row gives the comparison from the cohomology of $BG$ to smooth group cohomology. For the extension of van Est's theorem to Lie groupoids, see \cite{Crainic2003}, and for a cochain-level approach to the van Est differentiation and integration maps using the perturbation lemma, see \cite{MeinrenkenSalazar2020}. 

Our point of view is to retain the homotopy-coherent action of $G$ on its Chevalley--Eilenberg cochains and interpret continuous cohomology as derived global sections over $BG$.

\subsection*{Outline of the proof of the main theorem}
We first reformulate the van Est theorem in terms of derived global sections. For a Lie group \(G\) with Lie algebra \(\mathfrak g\), we construct an \(\infty\)-local coefficient system \(\mathscr L_{\mathrm{CE}}\) over \(BG\) with fiber \(C_{\mathrm{CE}}^*(\mathfrak g)\). Its transport is a homotopy-coherent refinement of the ordinary adjoint action of \(G\) on Lie algebra cochains. More concretely, smooth families of elements of \(G\) act on invariant differential forms on \(G\) by pullback, and the resulting transport involves both the adjoint action and contraction with the Maurer--Cartan form. Our refinement of van Est (\Cref{vanEst}) states that, for a Lie group satisfying the analytic hypotheses stated in \Cref{hyp} of \Cref{sec:ce-coefficients},
\[
 R\Gamma(BG;\mathscr L_{\mathrm{CE}})\simeq C^*_{\mathrm{cts}}(G;\bR).
\]
Moreover, evaluation at the basepoint of $BG$ recovers the van Est homomorphism.
To prove this theorem, we use the work of Brown--Szczarba on the continuous cohomology of simplicial spaces.  Let
\[
\Gamma_q=C^\infty(\Delta^q,G)^\delta,
\qquad
X_q=C^\infty(\Delta^q,G)/G,
\]
where $C^\infty(\Delta^q,G)$ means the space of smooth singular simplices in $G$ and $\delta$ means the same space with discrete topology. The simplicial space $X_\bullet$ is our model for the Maurer--Cartan simplicial space. The action of the simplicial group $\Gamma_\bullet$ from the left on $X_\bullet$ is our model for the homotopy-coherent $G$-action on the Maurer--Cartan space. This action also gives rise to an $\infty$-local coefficient system on $BG$, which is equivalent to $\mathscr L_{\mathrm{CE}}$, and we use it as an auxiliary object to prove the above version of the van Est theorem.

The advantage of using Brown--Szczarba's work is that it also works for regular Lie groups like the diffeomorphism group of compact manifolds (see Milnor's definition of regular Lie groups in \cite{Milnor1984}). Instead of Chevalley--Eilenberg cochains, we shall consider Gelfand--Fuks cochains (the continuous cochains on the Lie algebra of vector fields) and we denote the corresponding local coefficient system on $\BDiff(M)$ by $\mathscr L_{\mathrm{GF}}$.

Similarly, the action of $\Diff(M)$ on $\mathcal S(M)$ gives rise to an $\infty$-local coefficient system $\mathscr L_{\mathrm{Sect}}$ on $\BDiff(M)$ whose fiber is a cdga model for $\mathcal S(M)$. We shall see that

\[
R\Gamma(\BDiff(M);\mathscr L_{\mathrm{Sect}})
\simeq C_{\mathrm{Sing}}^*(\mathcal S(M)\hcoker\Diff(M);\bR).
\]
Consequently, our main theorem reduces to proving an equivalence of the underlying complexes of the two \(\infty\)-local coefficient systems over $\BDiff(M)$
\begin{equation}\label{lc}
    \mathscr L_{\mathrm{GF}}\simeq\mathscr L_{\mathrm{Sect}}.
\end{equation}

After this reduction, the key observation is that this equivalence can be established locally on \(M\). Both coefficient systems arise by restricting suitable functors
\[
\mathcal F_{\mathrm{GF}},\mathcal F_{\mathrm{Sect}}:
\mathsf{Mfld}_n\longrightarrow\mathsf{CDGA}_{\bR}
\]
to the object \(M\). Here \(\mathsf{Mfld}_n\) is the \(\infty\)-category of smooth \(n\)-manifolds and embeddings, and $\mathsf{CDGA}_{\bR}$ is the $\infty$-category of cdgas over the real numbers. The first functor satisfies Gelfand--Fuks cosheaf descent, while the second satisfies nonabelian Poincaré duality, using the connectivity properties of \(Y_n\). These results imply that, on manifolds admitting finite good covers, both functors are obtained by left Kan extension from their restrictions to the category of disks.

On a disk, we use the equivariant comparison of Hennion--Kapranov (\cite[Theorem~1.5.10 and the last paragraph of Section~1.5.F]{MR4536901}) after complexification and restriction to $\mathrm{GL}_n(\bR)$. Since both functors are left Kan extensions from disks, the local equivalence extends to a comparison of the complexified local coefficient systems. Compatibility with the real structures then gives the desired equivalence (\ref{lc}) of underlying real cochain complexes.

\subsection{Continuous invariants of foliated manifold bundles} We discuss the computational consequences of the main theorem and its proof.
Nils Prigge (see \cite[Theorem~1.4]{prigge2025note}) used rational homotopy theory to study the relative Gelfand--Fuks cohomology of $\bS^3$ with respect to $\mathrm{SO}_4(\bR)$ and obtained nontrivial classes and relations in the smooth cohomology of $\Diff_+(\bS^3)$ via the van Est-type comparison in this case. One immediate consequence of our main theorem and the fact that $Y_n$ is $2n$-connected is the following.

\begin{cor}\label{Cor:1}
    Let $M$ be a closed manifold. The comparison map induced by the unit of $\mathscr L_{\mathrm{GF}}$ (equivalently, pullback along the Borel projection under \Cref{thm:main-zigzag})
    \[
    H^*(\BDiff(M); \bR)\to H^*_{\mathrm{cts}}(\Diff(M); \bR),
    \]
    is an isomorphism for $*\leq \dim M$ and is injective for $*=\dim M+1$.
\end{cor}
\subsection{On the Kotschick--Morita problem}\Cref{thm:main-zigzag} can also be used to prove homological stability for the continuous cohomology of diffeomorphism groups. In particular, let $\Sigma_g$ be a closed oriented surface of genus $g$. Then we have the following.
\begin{thm}\label{stability}

    $H^*_{\mathrm{cts}}(\Diff_+(\Sigma_g);\bR)$ is independent of $g$ when $*\leq (2g-2)/3$ and in this range is isomorphic as a graded real vector space to the real cohomology of the basepoint component of the infinite loop space associated to the Madsen--Tillmann spectrum $\textnormal{MT}\theta_{Y_2}$ where $\theta_{Y_2}$ is the tangential structure given by $Y_2\hcoker \bS^1\to \textnormal{BO}_2$ (see \cite[Sections~1.1 and~1.5]{randal2009resolutions}
for these definitions).
\end{thm}
In fact, one can compute the stable Betti numbers explicitly. 
In particular, $H^3_{\mathrm{cts}}(\Diff_+(\Sigma_g);\bR)\cong\bR^2$ for $g\geq6$, generated by characteristic classes, known as Godbillon--Vey classes, of codimension $2$ foliations.

Let $\kappa_i\in H^{2i}(\BDiff_+(\Sigma_g);\bR)$ denote the Miller--Morita--Mumford (MMM) classes, obtained by integrating the $(i+1)$-st power of the Euler class of the vertical tangent bundle along the fiber of the universal surface bundle. We also use $\kappa_i$ to denote their images in continuous cohomology under the comparison map above. We prove the following.
\begin{thm}\label{KM}
In degrees $d\leq (2g-2)/3$, the kernel of
\[
 H^d(\BDiff_+(\Sigma_g);\bR)\longrightarrow H^d_{\mathrm{cts}}(\Diff_+(\Sigma_g);\bR)
\]
is the degree-$d$ part of the ideal $(\kappa_3,\kappa_4,\ldots)$. In particular, $\kappa_1^a\kappa_2^b$ is nonzero in continuous cohomology whenever $2a+4b\leq(2g-2)/3$, so $\kappa_2\neq0$ for $g\geq7$. Moreover, $\kappa_i$ vanishes in continuous cohomology for $i>2$ for every genus.
\end{thm}
Kotschick and Morita asked (\cite[Problem 4]{kotschick2005signatures}) whether $\kappa_2$ is non-trivial in $H^4(\BdDiff_+(\Sigma_g);\bR)$, and the nonvanishing of $\kappa_2$ in this theorem gives a continuous-cohomology counterpart of their question. We do not know whether the comparison from continuous to discrete group cohomology is injective in this degree.
\medskip

\begin{rem}
Morita observed that the odd MMM-classes $\kappa_i$ admit bounded
representatives on the mapping class group
\cite{morita1988bounded}. Pullback along the  projection
$\Diff_+(\Sigma_g)\to\operatorname{Mod}_g$ gives bounded refinements
\[
  \kappa_i^b\in
  H_{\mathrm{cb}}^{2i}(\Diff_+(\Sigma_g);\bR).
\]
\Cref{KM} implies the images of these classes in continuous
cohomology vanish for $i>2$ (this was first observed by  Morita's
Bott-vanishing argument
\cite[Theorem~8.1]{morita1987characteristic}).
We will prove elsewhere that, for each odd $i>2$ and sufficiently
large $g$, these bounded refinements can be chosen to be nonzero. 
They therefore give nonzero elements of
\[
  \ker\!\left(
  H_{\mathrm{cb}}^{2i}(\Diff_+(\Sigma_g);\bR)
  \longrightarrow
  H_{\mathrm{cts}}^{2i}(\Diff_+(\Sigma_g);\bR)
  \right).
\]
This answers a question posed to the author by Jonathan Bowden. 
\end{rem}

Sections~2--4 construct the local coefficient systems and prove our version of the van Est theorem without using the maximal compact subgroup (\Cref{vanEst}). In Sections~5--6 we formulate the two local-to-global comparisons on the same manifold category and prove the main theorem. The surface applications are proved in Section~7. Section~8 extends the Brown--Szczarba comparison to
locally contractible metrizable topological groups
and discusses its consequences for homeomorphism
groups of closed manifolds.
\subsection*{Acknowledgments} I was partially
supported by NSF CAREER Grant DMS-2239106 and Simons Fellowship (Grant 41001715) to help with a sabbatical leave. I am grateful to IHES for their hospitality while I was finishing this paper in Fall of 2026. I am thankful to my family, especially my parents who helped with babysitting while I was at IHES. I would like to thank Nils Prigge for inspiring discussions around using rational homotopy theory to calculate Gelfand--Fuks cohomology. I would also like to thank Bas Janssens, Xiang Tang and S\o ren Galatius for comments on the first draft of this work.

The earlier draft of this project was written in the Fall of 2024 and was circulated to interested individuals after I gave talks about it. However, the coherence issue was treated naively in that version. I am grateful to Owen Gwilliam, Ishan Levy, and Dustin Clausen for discussions regarding this paper that helped me rewrite it in its current form.

\subsection*{Use of AI} I used ChatGPT Astra for proofreading, and I revised the paper based on referee-style comments that it produced. I included two mathematical comments as \Cref{betti} and \ref{losik}. In \Cref{sec:stable-continuous-cohomology}, I only did low cohomological degree computations. ChatGPT suggested including the Poincaré series of all Betti numbers that I included in \Cref{betti}. An earlier draft contained a subsection intended to simplify the
fiber-integration argument in \cite{MR2722803}. In checking this argument,
ChatGPT pointed out that the injectivity assertion used in
\cite[Remark~4.7]{MR2722803} fails; this led me to remove that subsection
and include the calculation in Remark \ref{losik}. I take full responsibility for the content of this paper. 
\section{Construction of the local coefficient system \texorpdfstring{$\mathscr L_{\mathrm{CE}}$}{LCE} over \texorpdfstring{$BG$}{BG}}
\label{sec:ce-coefficients}
Let $G$ be a Lie group, possibly infinite-dimensional, satisfying the standing hypotheses below (\Cref{hyp}). We use the following convention for its Lie algebra $\mathfrak g=T_eG$: the bracket is defined by right-invariant vector fields, so $C^*_{\mathrm{CE}}(\mathfrak g)$ is identified with right-invariant forms on $G$ using $dh\,h^{-1}$.  For \(g\in G\), let $c_g$ be the conjugation map by $g$. When we differentiate it at the identity, we obtain the adjoint action $
\operatorname{Ad}_g:\mathfrak g\longrightarrow\mathfrak g
$. It commutes with the Lie bracket. Consider the continuous Chevalley--Eilenberg algebra
\[
C_{\mathrm{CE}}^k(\mathfrak g)=\operatorname{Alt}^k_{\mathrm{cts}}(\mathfrak g;\bR),
\]
the space of continuous alternating $k$-linear forms, with the usual Chevalley--Eilenberg differential and shuffle product. In finite dimensions this recovers $(\Lambda^\bullet\mathfrak g^\vee,d_{\mathrm{CE}})$; in infinite dimensions the exterior algebra of the continuous dual need not contain all continuous alternating forms. Then the action of $g$ on Chevalley--Eilenberg cochains $a\in C_{\mathrm{CE}}^*(\mathfrak g)$ is given by
\begin{equation}\label{rho}
(\rho_g a)(X_1,\ldots,X_k)
=
a(\operatorname{Ad}_{g^{-1}}X_1,\ldots,
\operatorname{Ad}_{g^{-1}}X_k).
\end{equation}
This action commutes with the differential $d_{\mathrm{CE}}$. For the diffeomorphism group $\Diff(M)$ of a closed manifold, this continuous cochain algebra is the Gelfand--Fuks cdga $C_{\mathrm{GF}}^*(\Vect(M))$ (see \cite{MR501010}).

When we have a family of elements in $G$, their actions on $C_{\mathrm{CE}}^*(\mathfrak g)$ should take into account the derivative in the parameter space direction (we shall see that this is related to contraction with a Maurer--Cartan element). To do this homotopy coherently, we shall define an $\infty$-local coefficient system $\mathscr L_{\mathrm{CE}}$ over $BG$. In particular, we want to construct
\[
\mathscr L_{\mathrm{CE}}\in
\operatorname{Fun}\bigl(\Pi_\infty BG,\mathsf{CDGA}_{\bR}\bigr),
\]
where $\Pi_\infty BG$ is the $\infty$-fundamental groupoid of $BG$ and $\mathsf{CDGA}_{\bR}$ is the \(\infty\)-category obtained from real cdgas $\mathsf{cdga}_{\bR}$ by inverting quasi-isomorphisms (see \cite[Definition~1.3.4.1]{LurieHA}).

\noindent {\bf Convention:} We denote by \(\mathsf{cdga}_{\bR}\) the ordinary category of unital commutative differential graded \(\bR\)-algebras, with cohomological grading, and set
\[
\mathsf{CDGA}_{\bR}
:=
N(\mathsf{cdga}_{\bR})[W_{\mathrm{qis}}^{-1}],
\]
where $W_{\mathrm{qis}}$ is the class of quasi-isomorphisms and localization is understood in the \(\infty\)-categorical sense \cite[Definition 1.3.4.1]{LurieHA}. Here $N$ is the ordinary nerve. In characteristic zero this localization presents the $\infty$-category of commutative algebra objects in the derived $\infty$-category of real cochain complexes (\cite[Proposition~7.1.4.11]{LurieHA}). For the topological cochain algebras used below, we also use the parametrized cdgas $\Omega^\bullet(\Delta^p;B)$ of smooth forms with values in $B$. For Chevalley--Eilenberg cochains this means smoothly parametrized continuous multilinear cochains with smooth joint evaluation, not an algebraic tensor product. We use parameter-change maps to construct functors into
$\mathsf{CDGA}_{\mathbb R}$ (rather than imposing a smooth enrichment on arbitrary real cdgas so we avoid working in the condensed setting).

To think about families of elements in $G$, for each $q\geq0$ let
\[
\Delta_qG=C^\infty(\Delta^q,G)
\]
be the space of smooth singular \(q\)-simplices, equipped with the \(C^\infty\)-topology. Pointwise multiplication makes \(\Delta_qG\) a group, and restriction along affine maps of simplices defines a simplicial group.
We denote by
\[
\Gamma_q=C^\infty(\Delta^q,G)^\delta
\]
the same group equipped with the discrete topology. Multiplication is pointwise, and an order-preserving map
\[
\alpha:[p]\longrightarrow[q]
\]
induces
\[
\alpha^*:\Gamma_q\longrightarrow\Gamma_p,
\qquad
\alpha^*c=c\circ\alpha_*,
\]
where \(\alpha_*:\Delta^p\to\Delta^q\) is the associated affine map.

Although each \(\Gamma_q\) is discrete, the simplicial direction retains the smooth paths and higher smooth simplices of \(G\). Under mild assumptions (which are satisfied by analytic conditions we shall impose on G later in \Cref{hyp}),  smooth singular simplices model the usual weak homotopy type (by smooth approximation on an open subset of a Fr\'echet space and smooth homotopy invariance). Thus the realization comparison (\cite{MR84138}) gives
\[
|\Gamma_\bullet|\xrightarrow{\simeq}G.
\]

To think about $\infty$-local coefficient systems over the homotopy type $BG$, we consider a model for the $\infty$-groupoid $\Pi_\infty BG$; we consider the category $\mathcal C_\Gamma$ below given by the Grothendieck construction of the levelwise classifying spaces of the simplicial group $\Gamma_\bullet$. Then, to define $\mathscr L_{\mathrm{CE}}$, we shall define a functor from $\mathcal C_\Gamma$ to $\mathsf{cdga}_{\bR}$ that sends morphisms to specified quasi-isomorphisms.

\begin{defn}
    \label{def:grothendieck-gamma}
The simplicial group $\Gamma_\bullet=C^\infty(\Delta^\bullet,G)^\delta$ gives a functor  $\Gamma_\bullet:\Delta^{\mathrm{op}}\to\mathsf{Grp}$, and let $\mathbf B\Gamma_q$ denote the
one-object groupoid with automorphism group $\Gamma_q$.
Define
\[
    \mathcal C_\Gamma
    :=
    \int_{\Delta^{\mathrm{op}}}\mathbf B\Gamma_\bullet.
\]
Explicitly, the objects of $\mathcal C_\Gamma$ are $
[q]=\{0<1<\cdots<q\}
$. A morphism
\[
    (\alpha,c):[q]\longrightarrow[p]
\]
consists of an order-preserving map $\alpha:[p]\to[q]$ and an
element $c\in\Gamma_p$. Given another morphism
$(\beta,d):[p]\to[r]$, composition is defined by
\[
    (\beta,d)\circ(\alpha,c)
    =
    \bigl(\alpha\circ\beta,\;d\,\beta^*c\bigr),
\]
where $\beta^*:\Gamma_p\to\Gamma_r$ is the simplicial structure
map. The identity of $[q]$ is $(\mathrm{id}_{[q]},e_q)$.
\end{defn}

By Thomason's homotopy colimit theorem
\cite[Theorem~1.2]{Thomason1979}, there is a natural weak
equivalence
\[
    \operatorname*{hocolim}_{[q]\in\Delta^{\mathrm{op}}}
    B\Gamma_q
    \xrightarrow{\simeq}
    |N\mathcal C_\Gamma|,
\]
where $B\Gamma_q=|N\mathbf B\Gamma_q|$.
Therefore, we have
\[
    |N\mathcal C_\Gamma|
    \simeq B|\Gamma_\bullet|
    \simeq BG.
\]

 To define the desired functor out of $\mathcal C_\Gamma$, for every \(q\), we assign to the object $[q]$ the cdga
\[
A_q=\Omega^*(\Delta^q\times G)^{G},
\]
where \(G\) acts by right multiplication on the second factor. With the invariant-form convention above, we identify $A_q$ with
\[
A_q\cong\Omega^*(\Delta^q;C^*_{\mathrm{CE}}(\mathfrak g)),
\]
using smoothly parametrized cochains as above. In finite dimensions this agrees with the algebraic tensor product $\Omega^*(\Delta^q)\otimes C^*_{\mathrm{CE}}(\mathfrak g)$. The identification follows by right translation of the tangent vectors in the $G$-direction to the identity, and smoothness is tested by joint evaluation on these vectors (see the convenient differential calculus in \cite{KrieglMichor1997}).
For a morphism $
(\alpha,c):q\longrightarrow p$
in \(\mathcal C_\Gamma\), we define
\[
H_{\alpha,c}:\Delta^p\times G\longrightarrow\Delta^q\times G,
\qquad
H_{\alpha,c}(t,h)=\bigl(\alpha_*(t),c(t)^{-1}h\bigr).
\]
This map commutes with right multiplication by \(G\), so its pullback preserves invariant forms. Put
\[
\mathcal A(\alpha,c)=H_{\alpha,c}^*:A_q\longrightarrow A_p.
\]
\begin{prop}\label{prop:1}
  The assignments \(q\mapsto A_q\) and \((\alpha,c)\mapsto H_{\alpha,c}^*\) define a covariant functor
\[
\mathcal A:\mathcal C_\Gamma\longrightarrow\mathsf{cdga}_{\bR},
\]
and every morphism is sent to a quasi-isomorphism.
\end{prop}

\begin{proof}
    Suppose  \((\alpha,c):q\to p\) and \((\beta,d):p\to r\) are composable arrows. Then it is easy to see that
\[
H_{\alpha,c}\circ H_{\beta,d}
=
H_{\alpha\beta,\;d\,\beta^*c}.
\]
Taking pullbacks gives exactly the functoriality required by \Cref{def:grothendieck-gamma}.

To verify the quasi-isomorphism assertion, which is the main content,  we can factor the map $\mathcal A(\alpha, c)$ as follows to consider its coordinates somewhat separately. The order-preserving map $\alpha$ induces \(\alpha^*:A_q\to A_p\) which is the ordinary pullback of differential forms in the simplex variable:
\[
\alpha^*:=(\alpha_*\times\operatorname{id}_G)^*:
\Omega^*(\Delta^q\times G)^{G}
\longrightarrow
\Omega^*(\Delta^p\times G)^{G}.
\]
Let $
F_c(t,h)=(t,c(t)^{-1}h)$.
Then we have $
\mathcal A(\alpha,c)=F_c^*\alpha^*$.
The map \(F_c^*\) is a cdga map and it is a quasi-isomorphism since $F_{c^{-1}}^*$ is its inverse. So we need to show that the map \(\alpha^*\) is a quasi-isomorphism. To do so, let
\[
j_q^A=\operatorname{pr}_G^*:A_0\longrightarrow A_q.
\]
We first observe that \(j_q^A\) is a quasi-isomorphism. Choose the first vertex \(v_0\in\Delta^q\), and let
\[
e_{v_0}:A_q\longrightarrow A_0
\]
be the restriction to \(\{v_0\}\times G\). Then
\[
e_{v_0}j_q^A=\operatorname{id}_{A_0}.
\]
Contracting the simplex to \(v_0\), while leaving the \(G\)-coordinate fixed, gives a chain homotopy
\[
j_q^A e_{v_0}\simeq\operatorname{id}_{A_q}.
\]
The homotopy operator is integration in the finite-dimensional interval variable, hence preserves smooth joint evaluation. The contraction commutes with right translations, so the operator preserves right-invariant forms. Hence \(j_q^A\) is a quasi-isomorphism. Note that $
\alpha^*j_q^A=j_p^A,$ so $\alpha^*$ is also a quasi-isomorphism.
\end{proof}
Recall that the $\infty$-category $\mathsf{CDGA}_{\bR}$ is the localization of $\mathsf{cdga}_{\bR}$ at the quasi-isomorphisms. The universal property of localization \cite[Definition~1.3.4.1]{LurieHA} therefore induces a functor
\[
\bar{\mathcal A}\colon\mathcal C_\Gamma
[\operatorname{Mor}(\mathcal C_\Gamma)^{-1}]
\longrightarrow
\mathsf{CDGA}_{\bR},
\]
since the functor \(\mathcal A\) takes every arrow to an equivalence. Our model for the $\infty$-groupoid $\Pi_\infty BG$, or the homotopy type of $BG$, is $\mathcal C_\Gamma[\operatorname{Mor}(\mathcal C_\Gamma)^{-1}]$. Indeed, the groupoid completion of an ordinary category is the homotopy type of its nerve. By the universal property of localization, restriction is fully faithful on diagrams that invert the specified arrows; in particular, cones from constant diagrams are unchanged. Thus limits of such diagrams can be computed before localization. We record the induced functor as follows.

\begin{defn}\label{L_CE}
    The Chevalley--Eilenberg \(\infty\)-local coefficient system is the above induced functor  $\bar{\mathcal A}$ that we denote by
\[
\mathscr L_{\mathrm{CE}}:
\Pi_\infty BG\longrightarrow
\mathsf{CDGA}_{\bR}.
\]

\end{defn}

Its fiber at the base point represented by \(q=0\) is
\[
(\mathscr L_{\mathrm{CE}})_*
\simeq A_0
\simeq \Omega^*(G)^G.
\]
 This cdga is isomorphic to $C_{\mathrm{CE}}^*(\mathfrak g)$. For the diffeomorphism group $\Diff(M)$ of a closed manifold, this fiber is isomorphic to $C_{\mathrm{GF}}^*(\Vect(M))$ (see \cite{MR501010} for more details). For this special case, we denote the Chevalley--Eilenberg \(\infty\)-local coefficient system over $\BDiff(M)$ by
\[
\mathscr L_{\mathrm{GF}}:
\Pi_\infty \BDiff(M)\longrightarrow
\mathsf{CDGA}_{\bR}.
\]
\begin{rem}
  The higher coherence follows from the strict functoriality of the diagram \(\mathcal A\). One can make explicit how a family of elements in $G$ acts on $C_{\mathrm{CE}}^*(\mathfrak g)$ using this perspective. Suppose $c: \Delta^1\to G$ is a smooth map. Recall that $F_c(t,h)=\bigl(t,c(t)^{-1}h\bigr)$ via which we pullback an invariant form on $G$ to get a form in $\Omega^*(\Delta^1\times G)^G$. Let us see what it does on an invariant one-form. Let
\[
 \lambda\coloneqq dh\,h^{-1},\qquad
 \xi_t\coloneqq c(t)^{-1}\dot c(t).
\]
The form $\lambda$ is right invariant and $\xi_t$ is the left-trivialized velocity of $c$, viewed as a tangent vector at the identity. Differentiating $c^{-1}c=e$ gives
\[
 F_c^*\lambda
 =d(c^{-1}h)(c^{-1}h)^{-1}
 =\operatorname{Ad}_{c^{-1}}\lambda-c^{-1}dc
 =\operatorname{Ad}_{c^{-1}}\lambda-\xi_t\,dt.
\]
Thus, for $a\in C_{\mathrm{CE}}^k(\mathfrak g)$, the pullback of its corresponding invariant form is
\[
 F_c^*a=\rho_{c(t)}a-dt\wedge\rho_{c(t)}\iota_{\xi_t}a,
\]
where the first term is the adjoint action (\ref{rho}) and the second records contraction by the Maurer--Cartan form. The same calculation with a higher-dimensional parameter space gives the higher components of the transport.
\end{rem}
Having defined the $\infty$-local coefficient system $\mathscr L_{\mathrm{CE}}$ over $BG$, we can take its (derived) global sections, which is the (homotopy) limit of the functor $\mathscr L_{\mathrm{CE}}$. Roughly speaking, this can be thought of as the homotopy fixed points $$C_{\mathrm{CE}}^*(\mathfrak g)^{hG}$$ by the coherent $G$-action on $C_{\mathrm{CE}}^*(\mathfrak g)$, and, for a finite-dimensional Lie group with finitely many components, \Cref{vanEst} together with the classical van Est isomorphism identifies its cohomology with the relative Chevalley--Eilenberg cohomology $H^*_{\mathrm{CE}}(\mathfrak g,K)$ for a maximal compact subgroup $K$.

To formulate the van Est isomorphism as derived global sections, we need some analytic hypotheses on the Lie group $G$.
\begin{hyp}\label{hyp}
Suppose that $G$ is a regular Lie group modeled on a separable smoothly definable Fr\'echet space, with reflexive Lie algebra $\mathfrak g$, and that $G$ has the smooth homotopy type of an open subset of a separable smoothly definable Fr\'echet space, in the sense of Brown--Szczarba \cite[\Cref{sec:ce-coefficients} and Theorem~2.1]{MR1295578}.
\end{hyp}

Throughout, regularity is understood in Milnor’s sense (\cite{Milnor1984}): smooth curves in the Lie algebra integrate into evolutions in the Lie group, with smooth dependence on the curve. Reflexivity and smooth Fréchet definability are understood in the sense of Brown--Szczarba \cite{MR1295578}. As explained in \cite[Corollary to Theorem~2.1]{MR1295578}, the diffeomorphism group of a closed manifold satisfies these hypotheses. They also hold for its open subgroups: one restricts the smooth homotopy equivalence to the corresponding union of components.

The first main step towards the main theorem is to prove the following version of the van Est isomorphism.

\begin{thm}[van Est as derived global sections]\label{vanEst}
Let $G$ be a Lie group satisfying \Cref{hyp}. Then there is an equivalence, natural with respect to smooth homomorphisms between such Lie groups, in the derived $\infty$-category of real cochain complexes
\[
R\Gamma(BG;\mathscr L_{\mathrm{CE}})
\simeq C^\ast_{\mathrm{cts}}(G;\bR).
\]
Under this equivalence, evaluation at the basepoint of \(BG\) induces the van Est homomorphism
\[
H^\ast_{\mathrm{cts}}(G;\bR)
\longrightarrow H^\ast_{\mathrm{CE}}(\mathfrak g).
\]
\end{thm}
We will prove this theorem in \Cref{sec:van-est-proof}. To be able to compute the derived global sections of $\mathscr L_{\mathrm{CE}}$ and prove \Cref{vanEst}, in the next section we will define another $\infty$-local coefficient system as an auxiliary object related to the continuous cohomology of the Maurer--Cartan simplicial space.

\section{Continuous cohomology of the Maurer--Cartan simplicial space}\label{ContBS}In a series of papers (\cite{MR929667, MR1098966, MR1295578, MR1361902, MR1269313}), Brown and Szczarba developed the theory of real homotopy types for simplicial spaces similar to Sullivan's rational homotopy theory for simplicial sets. What we need from their theory is to interpret their calculation (\cite[Theorem 2.1]{MR1295578}) of the continuous cohomology of the simplicial space
\[
\Delta_\bullet G/G
\]
as equivalences of local coefficient systems over $BG$.
\begin{rem}
    Note that the realization of the underlying simplicial set $(\Delta_\bullet G/G)^\delta$ has the same homotopy type as the homotopy fiber of the map $BG^\delta\to B|(\Delta_\bullet G)^\delta|\simeq BG$ which is denoted by $\overline{BG}$.
\end{rem}
\subsection{Review of Brown--Szczarba theory}  Here, we briefly recall definitions and theorems that we need to define the auxiliary local coefficient system over $BG$ to prove \Cref{vanEst}.

\begin{defn}\label{BS}
       Let $(X_{\bullet}, d_i, s_i)$ be a simplicial space where $d_i$ and $s_i$ are face and degeneracy maps respectively. Let the Brown--Szczarba cochain complex, $C_{\mathrm{cts}}^q(X_\bullet)$, be the space of all continuous maps $u\colon X_q\to \bR$ where $u\circ s_i=0$ for all $0\leq i<q$, equipped with the compact-open topology, as in \cite[Section~1]{MR1295578}. The differential is defined as follows $$\delta u:=\sum_{i=0}^{q+1} (-1)^i u\circ d_i.$$ Let $H^*_{\mathrm{cts}}(X_{\bullet})$ be the cohomology of $(C_{\mathrm{cts}}^q(X_\bullet), \delta)$.
\end{defn}

To apply spectral sequences as a computational tool for this cohomology theory (\cite[Section 4]{MR1269313}), we need the following notion.
\begin{defn}\label{split}
    Following Brown--Szczarba (\cite[Section~1]{MR1295578}), a topological cochain complex is {\em split} if it is continuously cochain homotopy equivalent to its cohomology complex with zero differential.
\end{defn}

To describe an analog of the de Rham theorem in this context, we first need to define differential forms on a simplicial space as a topological differential algebra. Let $\Omega^p_q$ be the space of
$C^{\infty}$ differential $p$-forms on the standard $q$-simplex $\Delta^q\subset \bR^{q+1}$ with the $C^{\infty}$-topology. For a fixed $p$, we have a simplicial space $\{ \Omega^p, d_i, s_i\}$ and for a fixed $q$, we have a topological cdga $\Omega_q=\oplus_p\Omega^p_q$.
\begin{defn}\label{def:1}
    The continuous de Rham forms are
    \[
   \Omega_{\mathrm{cts}}^p(X_{\bullet}):= \langle X_{\bullet}, \Omega^p\rangle,
    \]
    which is the space of continuous simplicial mappings from $X_{\bullet}$ to $\Omega^p$.  More explicitly, an element \(\omega\in\Omega_{\mathrm{cts}}^k(X_\bullet)\) consists of continuous maps
\[
\omega_n:X_n\longrightarrow\Omega^k(\Delta^n)
\]
such that, for every simplicial operator \(\theta:[m]\to[n]\),
\[
\omega_m(\theta^\ast y)=\theta^\ast\omega_n(y).
\]
The differential and multiplication are defined pointwise. Multiplication defines the continuous de Rham algebra $\Omega_{\mathrm{cts}}^*(X_{\bullet})$ and its cohomology is denoted by $H^*_{dR}(X_{\bullet})$.

\end{defn}
\begin{defn}
    To any topological dga $A$, its realization as a simplicial space is
    \[
    \Delta_{\bullet}(A)\coloneqq \langle A; \Omega^*_{\bullet}\rangle,
    \]
    where the right-hand side is the space of continuous dga maps.
\end{defn}
Note that there is a natural map
\[
i\colon A\to \Omega_{\mathrm{cts}}^*(\Delta_{\bullet}(A))
\]
defined by $i(a)(u)=u(a)$.

Brown--Szczarba (\cite[Theorem 2.4]{MR929667}) proved the following analog of the de Rham theorem in this context.
 \begin{thm}[Brown--Szczarba]\label{BSderham}
        There is a natural isomorphism $$\Psi\colon H^*_{dR}(X_{\bullet})\xrightarrow{\cong}H^*_{\mathrm{cts}}(X_{\bullet}).$$
    \end{thm}
Our standing assumption is that the Lie group $G$ satisfies \Cref{hyp}. We equip $C^*_{\mathrm{CE}}(\mathfrak g)$ with the topological conventions of Brown--Szczarba. Inversion identifies their left-invariant forms with the right-invariant forms used here (\cite[pp.~293--294]{MR1295578}); differential forms carry the smooth compact-open topology.

\begin{defn}
The realization of $C^\ast_{\mathrm{CE}}(\mathfrak g)$ is the
simplicial space
\[
    \mathsf{MC}_\bullet(\mathfrak g)
    \coloneqq
    \bigl\langle C^\ast_{\mathrm{CE}}(\mathfrak g);
                   \Omega_\bullet^\ast\bigr\rangle,
\]
whose space of $q$-simplices is
\[
    \mathsf{MC}_q(\mathfrak g)
    =
    \operatorname{Hom}_{\mathrm{cdga},\mathrm{cts}}
    \bigl(C^\ast_{\mathrm{CE}}(\mathfrak g),
          \Omega^*_{q}\bigr),
\]
with the compact-open topology.
\end{defn}

The following theorem is the cohomological comparison that we
will use.

\begin{thm}[Brown--Szczarba {\cite[Theorem~2.1]{MR1295578}}]
\label{BS1}
Under \Cref{hyp}, the evaluation morphism
\[
    i\colon C^\ast_{\mathrm{CE}}(\mathfrak g)
       \longrightarrow
       \Omega_{\mathrm{cts}}^\ast
       \bigl(\mathsf{MC}_\bullet(\mathfrak g)\bigr)
\]
is a quasi-isomorphism of underlying cdgas.
\end{thm}

As Brown--Szczarba note after their Theorem~2.1, continuity of the evaluation map itself is not asserted in general; only its algebraic quasi-isomorphism property is needed here.

We need a different identification of the Maurer--Cartan simplicial space $\mathsf{MC}_\bullet(\mathfrak g)$ that is more convenient for the purpose of proving \Cref{vanEst}. Consider the constant simplices in $\Delta_\bullet G$ that form a simplicial subgroup
identified with $G$. We take the quotient $\Delta_\bullet G/G$
by constant right multiplication.

\begin{prop}[Haefliger, Brown--Szczarba]\label{prop:haefliger-equivariant}
The right logarithmic derivative, 
\[
    f\longmapsto df\cdot f^{-1}
\]
induces a homeomorphism of simplicial spaces
\begin{equation}\label{Haefliger}
    \Delta_\bullet G/G
    \xrightarrow{\;\cong\;}
    \mathsf{MC}_\bullet(\mathfrak g).
\end{equation}
Under this identification, pointwise left multiplication by
$\Gamma_\bullet=(\Delta_\bullet G)^\delta$ corresponds to the gauge action
\[
    \gamma\cdot\alpha
    =
\operatorname{Ad}_\gamma\alpha + d\gamma\cdot\gamma^{-1}.
\]
\end{prop}

\begin{proof}
The simplicial homeomorphism is the one in \cite[p.~294]{MR1295578} (see also \cite[Theorem~2.3]{MR1098966}), applied via inversion to pass from left to right invariant forms. Explicitly, evaluation at the last vertex identifies $\Delta_qG/G$ with the space of smooth maps $f:\Delta^q\to G$ with $f(v_q)=e$, by $[f]\mapsto ff(v_q)^{-1}$. Brown--Szczarba use reflexivity to identify continuous cdga maps with Lie algebra-valued Maurer--Cartan forms, and regularity to integrate these forms with a prescribed initial value, continuously in the form. In our right-invariant convention the resulting homeomorphism is $[f]\mapsto df\,f^{-1}$; pullback along affine simplex operators commutes with the logarithmic derivative.

Finally, pointwise left multiplication commutes with constant
right multiplication, and
\[
    d(\gamma f)(\gamma f)^{-1}
    =
    d\gamma\cdot\gamma^{-1}
    +\operatorname{Ad}_\gamma(df\cdot f^{-1}).
\]
This proves the equivariance assertion.
\end{proof}

\subsection{Construction of the Brown--Szczarba \texorpdfstring{$\infty$}{infinity}-local coefficient system \texorpdfstring{$\mathscr L_{\mathrm{BS}}$}{LBS}} We discussed homotopy coherent $G$-action on $C^*_{\mathrm{CE}}(\mathfrak g)$. On the other hand by identifying $ \mathsf{MC}_\bullet(\mathfrak g)$ with $\Delta_\bullet G/G$ as in \Cref{prop:haefliger-equivariant}, we obtain an action of $\Gamma_\bullet=(\Delta_\bullet G)^\delta$ on $\Delta_\bullet G/G$ from left. We want to think about these coherent actions to promote the equivalence of cdgas in \Cref{BS1} to an equivalence of local coefficient systems over $BG$.

First, we shall define a covariant functor
$
\mathcal A_{\mathrm{BS}}:\mathcal C_\Gamma\longrightarrow
\mathsf{cdga}_{\bR},
$
that sends every morphism in $\mathcal C_\Gamma$ to a quasi-isomorphism so that it induces a functor in
\[
\mathscr L_{\mathrm{BS}}\in \operatorname{Fun}
\bigl(\Pi_\infty BG,\mathsf{CDGA}_{\bR}\bigr),
\]
whose fiber at a basepoint is $\Omega^*_{\mathrm{cts}}(\Delta_\bullet G/G)$ and it is equivalent to the local coefficient system $\mathscr L_{\mathrm{CE}}$ over $BG$.

We distinguish the geometric simplex \(\Delta^q\) from the representable simplicial set \(\Delta[q]\), whose \(n\)-simplices are
\[
\Delta[q]_n=\operatorname{Hom}_{\Delta}([n],[q]).
\]
 Recall that a morphism
\[
(\alpha,c):q\longrightarrow p
\]
in \(\mathcal C_\Gamma\) consists of a simplicial operator \(\alpha:[p]\to[q]\) and an element \(c\in\Gamma_p\), and composition is
\[
(\beta,d)\circ(\alpha,c)
=
(\alpha\beta,\;d\,\beta^\ast c).
\]
Let $P(q)=\Delta[q]\times\Delta_\bullet G/G$.
To the object $[q]$ we assign the cdga
\[
C_q
:=\Omega_{\mathrm{cts}}^*(P(q)).
\]
For a morphism \((\alpha,c):q\to p\), define
\[
P_{\alpha,c}:P(p)\longrightarrow P(q)
\]
in simplicial degree \(n\) by
\begin{equation}\label{eq:1}
P_{\alpha,c}(\theta,[f])
=
\bigl(\alpha\theta,\;[(\theta^\ast c)^{-1}f]\bigr),
\end{equation}
where
\[
\theta:[n]\longrightarrow[p],
\qquad
f:\Delta^n\longrightarrow G,
\qquad
\theta^\ast c=c\circ\theta.
\]
The product in (\ref{eq:1}) is pointwise multiplication of smooth maps \(\Delta^n\to G\).
This formula is independent of the representative \(f\), because left multiplication commutes with constant right multiplication. It defines a continuous simplicial map. Moreover,
\[
P_{\alpha,c}\circ P_{\beta,d}
=
P_{\alpha\beta,\;d\,\beta^\ast c}.
\]
Consequently, pullback defines a covariant functor
\[
\mathcal A_{\mathrm{BS}}:\mathcal C_\Gamma
\longrightarrow \mathsf{cdga}_{\bR},
\qquad
\mathcal A_{\mathrm{BS}}(q)=C_q,
\qquad
\mathcal A_{\mathrm{BS}}(\alpha,c)=P_{\alpha,c}^*.
\]
\begin{prop}\label{prop:2}
Every morphism of \(\mathcal C_\Gamma\) is sent by \(\mathcal A_{\mathrm{BS}}\) to a quasi-isomorphism.
\end{prop}
\begin{proof}
    The proof parallels that of \Cref{prop:1}; we recall the
steps to fix notation.  Projection onto the second factor induces
\[
j_q^C:
C_0=\Omega_{\mathrm{cts}}^\ast(\Delta_\bullet G/G)
\longrightarrow
C_q.
\]
The simplicial set \(\Delta[q]\) contracts to its first vertex, so
\[
\Delta[q]\times \Delta_\bullet G/G\longrightarrow \Delta_\bullet G/G
\]
is a simplicial homotopy equivalence. Thus $j_q^C$ is a quasi-isomorphism by \Cref{BSderham} and the usual cochain homotopy induced by a continuous simplicial homotopy. Now factor
\[
P_{\alpha,c}
=
(\alpha\times\mathrm{id})\circ P_{\mathrm{id},c}.
\]
The map \(P_{\mathrm{id},c}\) is a simplicial homeomorphism, with inverse \(P_{\mathrm{id},c^{-1}}\). Also,
\[
(\alpha\times\mathrm{id})^\ast j_q^C=j_p^C,
\]
so \((\alpha\times\mathrm{id})^\ast\) is a quasi-isomorphism by two-out-of-three. Therefore \(P_{\alpha,c}^\ast\) is a quasi-isomorphism.
\end{proof}

\begin{defn}
 Since the functor \(\mathcal A_{\mathrm{BS}}\) sends morphisms to quasi-isomorphisms, it induces a functor from $\infty$-groupoid completion
\[
\mathcal C_\Gamma
[\operatorname{Mor}(\mathcal C_\Gamma)^{-1}]
\simeq
\Pi_\infty BG,
\]
to the localization of cdgas at quasi-isomorphisms. Hence, it determines a functor
\[
\mathscr L_{\mathrm{BS}}:
\Pi_\infty BG\longrightarrow\mathsf{CDGA}_{\bR}.
\]
We call this the Brown--Szczarba local coefficient system. Its fiber at the distinguished point is
\[
\mathscr L_{\mathrm{BS}}(\ast)
=
C_0
=
\Omega_{\mathrm{cts}}^\ast(\Delta_\bullet G/G).
\]
\end{defn}
To compare the local coefficient system $\mathscr L_{\mathrm{BS}}$ with $\mathscr L_{\mathrm{CE}}$, we need to define a natural transformation between them. Recall the diagram defining \(\mathscr L_{\mathrm{CE}}\) is given by
\[
A_q=\Omega^\ast(\Delta^q\times G)^{G},
\qquad
\mathcal A(\alpha,c)=H_{\alpha,c}^\ast.
\]
\begin{defn}
   Define
\[
\eta_q:A_q\longrightarrow C_q
\]
by
\begin{equation}\label{eq:2}
\bigl(\eta_q(\omega)\bigr)_n(\theta,[f])
=
(\theta,f)^\ast\omega,
\end{equation}
where
\[
(\theta,f):\Delta^n\longrightarrow\Delta^q\times G,
\qquad
t\longmapsto\bigl(\theta(t),f(t)\bigr).
\]
Thus an invariant differential form on \(\Delta^q\times G\) is evaluated on the graph of each smooth simplex \(f\), together with its parameter map \(\theta\).
\end{defn}

\begin{prop}
 The maps \(\eta_q\) define a natural transformation
\[
\eta:\mathcal A\longrightarrow\mathcal A_{\mathrm{BS}}
\]
whose components are quasi-isomorphisms. Therefore, in $\operatorname{Fun}
\bigl(\Pi_\infty BG,\mathsf{CDGA}_{\bR}\bigr)$ they induce an equivalence
\[
\eta:\mathscr L_{\mathrm{CE}}
\xrightarrow{\;\simeq\;}
\mathscr L_{\mathrm{BS}}.
\]

\end{prop}
\begin{proof}
Right invariance gives
\[
(\theta,fh)^\ast\omega=(\theta,f)^\ast\omega
\qquad(h\in G),
\]
so the formula defining \(\eta_q\) is independent of the representative \(f\). For fixed \(\omega\) and \(\theta\), pullback depends continuously on \(f\) in the smooth compact-open topology. Moreover, pullback is compatible with simplicial operators, the differential, and multiplication. Thus
\[
\eta_q:A_q\longrightarrow C_q,
\qquad
\eta_q(\omega)(\theta,[f])=(\theta,f)^\ast\omega,
\]
is a well-defined cdga morphism.
For a morphism \((\alpha,c):q\to p\), the identity
\[
H_{\alpha,c}\circ(\theta,f)
=
\bigl(\alpha\theta,(\theta^\ast c)^{-1}f\bigr)
\]
implies
\[
\eta_p\circ H_{\alpha,c}^\ast
=
P_{\alpha,c}^\ast\circ\eta_q.
\]
Hence the maps \(\eta_q\) define a natural transformation
\[
\eta:\mathcal A\longrightarrow\mathcal A_{\mathrm{BS}}.
\]
Let \(j_q^A:A_0\to A_q\) and \(j_q^C:C_0\to C_q\) be the projection pullbacks considered in \Cref{prop:1} and \Cref{prop:2}. Naturality gives the commutative square
\[
\begin{tikzcd}
 A_0\arrow[r,"\eta_0"]\arrow[d,"j_q^A"'] & C_0\arrow[d,"j_q^C"]\\
 A_q\arrow[r,"\eta_q"'] & C_q.
\end{tikzcd}
\]
Both vertical maps are quasi-isomorphisms. It therefore suffices to prove that \(\eta_0\) is a quasi-isomorphism. The map \(\eta_0\) is the Brown--Szczarba evaluation map of \Cref{BS1}, expressed in the right-invariant convention via inversion. Hence \(\eta_0\) is a quasi-isomorphism, and the commutative square implies that every \(\eta_q\) is a quasi-isomorphism.

Finally, after passage to \(\mathsf{CDGA}_{\bR}\), both diagrams invert every morphism of \(\mathcal C_\Gamma\). The universal property of localization therefore descends \(\eta\) to a natural transformation between their associated local coefficient systems over \(BG\). Its components are equivalences, so it induces $
\mathscr L_{\mathrm{CE}}
\xrightarrow{\;\simeq\;}
\mathscr L_{\mathrm{BS}}.
$
\end{proof}

Taking limits of the equivalent local coefficient systems gives
\begin{equation}\label{vebs}
   R\Gamma(BG;\mathscr L_{\mathrm{CE}})
\simeq
R\Gamma(BG;\mathscr L_{\mathrm{BS}})
\simeq
\operatorname*{holim}_{q\in\mathcal C_\Gamma}
\Omega_{\mathrm{cts}}^\ast
\bigl(\Delta[q]\times \Delta_\bullet G/G\bigr).
\end{equation}

As we shall see in the next section, we use the above equivalences to prove our version of the van Est isomorphism.

\section{Proof of \texorpdfstring{$R\Gamma(BG;\mathscr L_{\mathrm{CE}})\simeq C^*_{\mathrm{cts}}(G)$}{the derived van Est theorem}}
\label{sec:van-est-proof}

By (\ref{vebs}), the proof of \Cref{vanEst} reduces to showing that
\begin{equation}\label{eq:3}
  \operatorname*{holim}_{q\in\mathcal C_\Gamma}
  \Omega^*_{\mathrm{cts}}(\Delta[q]\times X_\bullet)
  \simeq C^*_{\mathrm{cts}}(G;\bR),
\end{equation}
where $X_\bullet=\Delta_\bullet G/G$. Here the equivalence is in the derived $\infty$-category of real cochains, and we are not concerned with multiplicative structure. Since the forgetful functor from $\mathsf{CDGA}_{\bR}$ to the
derived $\infty$-category of real cochain complexes preserves limits
(see \cite[Section~3.2.2 and Proposition~7.1.4.11]{LurieHA}), it suffices to compute the underlying
cochain complex of the derived global sections.

We will prove (\ref{eq:3}) in two steps. First, we show that the homotopy limit over $\mathcal C_\Gamma$ on the left side of (\ref{eq:3}) computes the continuous cohomology of the simplicial space given by the action of $\Gamma_\bullet=(\Delta_\bullet G)^\delta$ on $X_\bullet$.

Then the second step is to use techniques from Brown--Szczarba's theory to show that the continuous cohomology of this simplicial space given by the bar construction is isomorphic to the continuous cohomology of $G$.
\subsection{Derived global sections and the bar construction}
Here we do the first step, which is mainly about the meaning of the homotopy limit over $\mathcal C_{\Gamma}$.

As it becomes clear from the following proposition, one can formulate it for any simplicial group $\Gamma_\bullet$, but we specialize to our case of interest $\Gamma_\bullet=(\Delta_\bullet G)^\delta$ acting on $X_\bullet$.  Let
\[
 B_{p,q}:=\Gamma_q^p\times X_q,
 \qquad
 \mathcal B_\bullet:=\operatorname{diag}B_{\bullet,\bullet},
 \qquad
 P(q):=\Delta[q]\times X_\bullet.
\]
We use
unnormalized cochains in the double complexes below; normalization does
not change their continuous cochain homotopy type.

\begin{prop}\label{prop:derived-sections-bar}
There is a natural zig-zag of quasi-isomorphisms
\[
 \operatorname*{holim}_{q\in\mathcal C_\Gamma}
 \Omega^*_{\mathrm{cts}}(P(q))
 \simeq C^*_{\mathrm{cts}}(\mathcal B_\bullet;\bR)
 \simeq_h \operatorname{Tot}_{p,q}
 \textnormal{Map}_{\mathrm{cts}}(\Gamma_q^p\times X_q,\bR),
\]
where $\simeq_h$ denotes continuous cochain homotopy equivalence.
\end{prop}

\begin{proof}
The main part of the proof is to show that $ \operatorname*{holim}_{q\in\mathcal C_\Gamma}
 \Omega^*_{\mathrm{cts}}(P(q))$ is quasi-isomorphic to the continuous cochain complex of the bisimplicial space $B_{\bullet,\bullet}$. The second (continuous) cochain homotopy equivalence is the standard Eilenberg--Zilber argument.

\noindent{\bf Step 1:} The first step is to substitute continuous de Rham forms with continuous real valued functions. By \Cref{BSderham}, integration over simplices gives an objectwise quasi-isomorphism of diagrams
\[
\Omega_{\mathrm{cts}}^*(P(q))
\xrightarrow{\simeq}
C_{\mathrm{cts}}^*(P(q);\bR).
\]
Therefore, as a first step we have
\[
\operatorname*{holim}_{\mathcal C_\Gamma}
\Omega_{\mathrm{cts}}^*(P(q))
\simeq
\operatorname*{holim}_{\mathcal C_\Gamma}
C_{\mathrm{cts}}^*(P(q);\bR).
\]
The advantage of the latter is that continuous functions on a coproduct can be identified with the product of continuous functions. So
we shall identify $\operatorname*{holim}_{\mathcal C_\Gamma}
C_{\mathrm{cts}}^*(P(q);\bR)$  with the continuous cochains of the homotopy colimit of \(P\). We use the simplicial replacement model for this homotopy colimit, namely the diagonal of the bisimplicial space
\[
W_{p,r}
:=
\coprod_{q_0\to\cdots\to q_p}
P(q_0)_r,
\]
where the coproduct is indexed by chains of morphisms in \(\mathcal C_\Gamma^{\mathrm{op}}\). Since continuous cochains take coproducts to products, we have
\[
\textnormal{Map}_{\mathrm{cts}}(W_{p,r},\bR)
\cong
\prod_{q_0\to\cdots\to q_p}
\textnormal{Map}_{\mathrm{cts}}(P(q_0)_r,\bR).
\]
The right-hand side is precisely the degree-\((p,r)\) term of the cosimplicial replacement computing the homotopy limit of \(C_{\mathrm{cts}}^*(P(q);\bR)\), using unnormalized cochains. Thus, by the Bousfield--Kan formula for homotopy limits and then the cosimplicial Eilenberg--Zilber theorem,
\[
\begin{aligned}
\operatorname*{holim}_{\mathcal C_\Gamma}
C_{\mathrm{cts}}^*(P(q);\bR)
&\simeq\operatorname{Tot}_{p,r}C(W_{p,r},\bR)\\
&\simeq_h C_{\mathrm{cts}}^*(\operatorname{diag}W;\bR).
\end{aligned}
\]
In other words, in the simplicial replacement model, we have
\begin{equation}\label{eq:holim-replacement}
\operatorname*{holim}_{\mathcal C_\Gamma}
C_{\mathrm{cts}}^*(P(q);\bR)
\simeq
C_{\mathrm{cts}}^*\left(
\operatorname*{hocolim}_{\mathcal C_\Gamma^{\mathrm{op}}}
P(q);\bR
\right).
\end{equation}

\noindent {\bf Step 2:} To compare the homotopy colimit on the right-hand side of (\ref{eq:holim-replacement}) with the bar construction, we first compare the two levelwise using left Kan extensions and then realize the comparison by continuous simplicial homotopy equivalences in Step~3. 

Fix a simplicial degree \(r\) and consider the inclusion
\[
j_r:\mathbf B\Gamma_r^{\mathrm{op}}
\longrightarrow\mathcal C_\Gamma^{\mathrm{op}}
\]
of the automorphism group of \([r]\). For brevity, let us write \(I=\mathcal C_\Gamma^{\mathrm{op}}\) and \(H_r=\Gamma_r^{\mathrm{op}}\), and regard \(X_r\) as a left \(H_r\)-space via the inverse of the original \(\Gamma_r\)-action.

The key observation is that \(P(-)_r\) is the left Kan extension of \(X_r\) along \(j_r\). Indeed, the representable functor
\[
K_r(q):=\operatorname{Hom}_{I}(r,q)
\]
carries a right \(H_r\)-action by precomposition, and the definition of \(\mathcal C_\Gamma\) gives an identification of right \(H_r\)-spaces
\[
K_r(q)\cong\Delta[q]_r\times H_r.
\]
Therefore, we have
\[
(\operatorname{Lan}_{j_r}X_r)(q)
\cong K_r(q)\times_{H_r}X_r
\cong\Delta[q]_r\times X_r
=P(q)_r.
\]

Explicitly, the second identification sends the class of $(\theta,c;x)$ to $(\theta,c^{-1}\cdot x)$, where $c\in H_r$ is viewed as an element of $\Gamma_r$ in the latter expression. Its naturality in $q$ follows from the composition law in $\mathcal C_\Gamma$ and (\ref{eq:1}).

Since \(K_r(q)\) is free as a right \(H_r\)-space, the augmentation from the two-sided bar model of the homotopy left Kan extension
\[
\mathrm B_\bullet(K_r(q),H_r,X_r)
\longrightarrow K_r(q)\times_{H_r}X_r
\]
is a continuous simplicial homotopy equivalence. In fact, under the above identification of \(K_r(q)\), this is the augmentation
\[
\Delta[q]_r\times
\mathrm B_\bullet(H_r,H_r,X_r)
\longrightarrow\Delta[q]_r\times X_r,
\]
which admits the standard extra-degeneracy contraction. Thus the ordinary left Kan extension also computes the homotopy left Kan extension. By transitivity of homotopy left Kan extensions, we obtain
\begin{equation}\label{eq:levelwise-lan}
\operatorname*{hocolim}_{I}P(-)_r
\simeq
\operatorname*{hocolim}_{I}
\operatorname{Lan}^{h}_{j_r}X_r
\simeq
\operatorname*{hocolim}_{\mathbf BH_r}X_r.
\end{equation}

\noindent{\bf Step 3:} To conclude from the levelwise equivalence (\ref{eq:levelwise-lan}) that the continuous cochains of the corresponding simplicial spaces are quasi-isomorphic, we realize it by a zig-zag of levelwise continuous simplicial homotopy equivalences, with comparison maps compatible with the simplicial operators in $r$. The latter homotopy colimit in (\ref{eq:levelwise-lan}) is modeled by the action bar construction \(\mathrm B_\bullet(*,H_r,X_r)\), which is identified with \(\mathrm B_\bullet(*,\Gamma_r,X_r)\) via inversion.

Since we are interested in continuous cohomology, we shall implement (\ref{eq:levelwise-lan}) by explicit bar models. To this end, consider the double bar construction
\[
U_{p,k,r}
:=
\coprod_{q_0\to\cdots\to q_p}
K_r(q_0)\times H_r^k\times X_r,
\]
where the \(p\)-direction is the simplicial replacement over \(I\) and the \(k\)-direction is the two-sided bar construction computing the homotopy left Kan extension.

The augmentation in the \(k\)-direction gives
$
U_{p,\bullet,r}\longrightarrow W_{p,r},
$ which, by the freeness argument above, is a continuous simplicial homotopy equivalence for each \(p,r\).

On the other hand, we have
\[
U_{\bullet,k,r}
\cong N_\bullet(r\downarrow I)\times H_r^k\times X_r.
\]
Indeed, an element in the simplicial replacement of \(K_r\) is precisely a chain
\[
r\longrightarrow q_0\longrightarrow\cdots\longrightarrow q_p.
\]
Since the undercategory \((r\downarrow I)\) has the initial object \(\operatorname{id}_r\), its nerve admits the standard simplicial contraction. Hence the augmentation in the \(p\)-direction
\[
U_{\bullet,k,r}
\longrightarrow H_r^k\times X_r
\cong B_{k,r}
\]
is also a continuous simplicial homotopy equivalence for each \(k,r\).
Both augmentations are compatible with the simplicial structure in $r$: an operator $\lambda:[s]\to[r]$ induces $K_r(q)\to K_s(q)$ by precomposition with the arrow $s\to r$ in $I$ represented by $(\lambda,e_s)$, together with the structure maps $H_r\to H_s$ and $X_r\to X_s$. These maps respect the balanced products and the bar operators. The chosen contracting homotopies need not be natural in $r$.

Applying continuous cochains and the spectral sequences associated with the corresponding total complexes, the two augmentations therefore give a zigzag of quasi-isomorphisms
\[
\operatorname{Tot}_{p,r}\textnormal{Map}_{\mathrm{cts}}(W_{p,r},\bR)
\xrightarrow{\simeq}
\operatorname{Tot}_{p,k,r}\textnormal{Map}_{\mathrm{cts}}(U_{p,k,r},\bR)
\xleftarrow{\simeq}
\operatorname{Tot}_{k,r}\textnormal{Map}_{\mathrm{cts}}(B_{k,r},\bR).
\]
Equivalently, by naturality of the Eilenberg--Zilber comparisons, the augmentations on diagonals
\[
\operatorname{diag}W\longleftarrow\operatorname{diag}U
\longrightarrow\mathcal B_\bullet
\]
induce quasi-isomorphisms on continuous cochains. Here $\operatorname{diag}U$ is the diagonal in all three simplicial directions.
Finally, applying the cosimplicial Eilenberg--Zilber theorem to $B_{\bullet,\bullet}$, we obtain
\[
C_{\mathrm{cts}}^*(\mathcal B_\bullet;\bR)
\simeq_h
\operatorname{Tot}_{p,r}\textnormal{Map}_{\mathrm{cts}}(\Gamma_r^p\times X_r,\bR).
\]
The maps and homotopies in this comparison are continuous since they are finite sums of pullbacks along simplicial operators. Combining these equivalences with (\ref{eq:holim-replacement}) proves the proposition.
\end{proof}

\subsection{Continuous cohomology of the bar construction}

We next show that $C^*_{\mathrm{cts}}(\mathcal B_\bullet;\bR)$
computes continuous group cohomology. Consider the simplicial space
\[
 \mathcal E_\bullet:=\operatorname{diag}
 \mathrm B_\bullet(*,\Gamma_\bullet,\Delta_\bullet G),
 \qquad \mathcal E_n=\Gamma_n^n\times\Delta_nG.
\]
The right action of the constant subgroup $G$ on the last factor gives
$\mathcal E_\bullet/G=\mathcal B_\bullet$.

We first record the precise form of the continuous-to-discrete comparison in the form that we need, which is extracted from \cite{MR1295578}.
\begin{lem}\label{lem:bs-continuous-discrete}
Let $Z$ be a smooth Fr\'echet manifold having the smooth homotopy type of an open subset of a Fr\'echet space. Then the inclusion
\[
 j:C^*_{\mathrm{cts}}(\Delta_\bullet Z;\bR)
 \longrightarrow C^*((\Delta_\bullet Z)^\delta;\bR)
\]
is a continuous cochain homotopy equivalence, where the cochains carry the compact-open topology.
\end{lem}
\begin{proof}
This is mainly in the argument of Brown--Szczarba (\cite[Theorems~1.2 and~1.6, Proposition~1.4 and Sections~4--5]{MR1295578}).
By smooth homotopy invariance, it suffices to treat an open subset
of a Fr\'echet space. Brown--Szczarba's \v{C}ech argument compares
both cochain complexes with the same nerve complex by continuous
cochain homotopy equivalences, compatibly with the natural
inclusion; see \cite[Proposition~1.4 and Sections~4--5]{MR1295578}.
\end{proof}

\begin{lem}\label{lem:mixed-bar-split}
Under \Cref{hyp}, the continuous cochain complex of
$\mathcal E_\bullet$ is continuously cochain homotopy equivalent to
$\bR$. In particular, it is split in the sense of \Cref{split}.
\end{lem}

\begin{proof}
By \Cref{lem:bs-continuous-discrete}, the natural inclusion
\[
 j:C^*_{\mathrm{cts}}(\Delta_\bullet G;\bR)
 \longrightarrow C^*(\Gamma_\bullet;\bR)
\]
is a continuous cochain homotopy equivalence.

For fixed $p$, apply Eilenberg--Zilber to the bisimplicial space
$(a,b)\mapsto\Gamma_a^p\times\Delta_bG$. Since
\[
 \text{Map}_{\mathrm{cts}}(\Gamma_a^p\times\Delta_bG,\bR)
 =\prod_{\Gamma_a^p} \text{Map}_{\mathrm{cts}}(\Delta_bG,\bR),
\]
with the compact-open topology on the left and the product topology on the right (a compact set meets only finitely many discrete components), applying $j$ coordinatewise gives a continuous cochain homotopy equivalence
\[
 C^*_{\mathrm{cts}}(\Gamma_\bullet^p\times\Delta_\bullet G;\bR)
 \longrightarrow C^*(\Gamma_\bullet^{p+1};\bR).
\]
These comparison maps are the inclusions of continuous into all cochains and hence commute with the bar operators. The strengthened
double complex theorem \cite[Theorem~3.1]{MR1295578}, applied to their
columnwise mapping cones, implies that the induced map on total complexes
is a continuous cochain homotopy equivalence. A second application of
Eilenberg--Zilber therefore gives
\[
 C^*_{\mathrm{cts}}(\mathcal E_\bullet;\bR)
 \simeq_h C^*(\operatorname{diag}
 \mathrm B_\bullet(*,\Gamma_\bullet,\Gamma_\bullet);\bR)
 \simeq_h\bR.
\]
The last equivalence follows from the standard extra degeneracy of the
one-sided bar, natural in the simplicial group $\Gamma_\bullet$.
\end{proof}

Notice that one cannot apply the extra degeneracy directly to
$\mathrm B_p(*,\Gamma_q,\Delta_qG)$, since it would insert an element of
$\Delta_qG$ into the discrete group $\Gamma_q$. This is why we need the
continuous-to-discrete comparison of Brown--Szczarba.

\begin{prop}\label{prop:bar-continuous-group-cochains}
Under \Cref{hyp}, there is a natural quasi-isomorphism
\[
 \varepsilon^*:C^*_{\mathrm{cts}}(G;\bR)
 \longrightarrow C^*_{\mathrm{cts}}(\mathcal B_\bullet;\bR).
\]
\end{prop}

\begin{proof} We shall first find a natural zig-zag of quasi-isomorphisms between $C^*_{\mathrm{cts}}(G;\bR)$ and $C^*_{\mathrm{cts}}(\mathcal B_\bullet;\bR)$. To do so, let us observe that  $\mathcal E_\bullet\longrightarrow\mathcal B_\bullet$ is a principal twisted Cartesian product similar to \cite[Proposition 2.4]{MR1098966}.
Evaluation at the last vertex gives degreewise homeomorphisms
\[
 \mathcal E_n\longrightarrow\mathcal B_n\times G,\qquad
 (\gamma_1,\ldots,\gamma_n;f)
 \longmapsto((\gamma_1,\ldots,\gamma_n;[f]),f(v_n)).
\]
Their inverses use the normalized representative $ff(v_n)^{-1}$.
These homeomorphisms commute with all simplicial operators except for
the last face, whose discrepancy is given by the twisting function
\[
 \tau_n(\gamma_1,\ldots,\gamma_n;[f])
 =\gamma_n(v_{n-1})f(v_{n-1})f(v_n)^{-1}.
\]
Thus $\mathcal E_\bullet\cong\mathcal B_\bullet\times_\tau G$ as a
principal twisted Cartesian product.

Let $E_nG=G^{n+1}$ be the homogeneous universal bar construction, with
its diagonal right $G$-action and with faces given by deletion of
coordinates. Put
\[
 \mathcal Z_\bullet=(\mathcal E_\bullet\times E_\bullet G)/G
\]
using the diagonal right action. The projections
\[
 \mathcal B_\bullet\xleftarrow{\pi_{\mathcal B}}
 \mathcal Z_\bullet\xrightarrow{\pi_G}\mathrm B_\bullet G
\]
are twisted Cartesian products with group $G$ and fibers $E_\bullet G$
and $\mathcal E_\bullet$, respectively. Their twisting functions are
those of $\mathcal E_\bullet\to\mathcal B_\bullet$ and
$E_\bullet G\to\mathrm B_\bullet G$, with $G$ acting on each fiber by
$g\cdot x=xg^{-1}$ (cf.~\cite[proof of Proposition~2.4]{MR1098966}).

The continuous Serre spectral sequence of Brown--Szczarba (\cite[Section~8]{MR929667}, \cite[Theorem~6.1]{MR1098966}; see also \cite[Section~4]{MR1269313}) applies to twisted Cartesian products in compactly generated simplicial spaces with split fiber and constant simplicial structure group. In our case all spaces are compactly generated (the degreewise descriptions above are products of metrizable spaces and discrete sets). Both fibers are split and have the continuous cohomology of a point, by the usual extra degeneracy for $E_\bullet G$ and \Cref{lem:mixed-bar-split} for $\mathcal E_\bullet$. The action on their degree-zero cohomology is trivial. Thus both spectral sequences collapse to the bottom row, and their edge maps are the pullbacks of the projections. We obtain the zig-zag of quasi-isomorphisms
\[
 C^*_{\mathrm{cts}}(\mathrm B_\bullet G;\bR)
 \xrightarrow[\simeq]{\pi_G^*}
 C^*_{\mathrm{cts}}(\mathcal Z_\bullet;\bR)
 \xleftarrow[\simeq]{\pi_{\mathcal B}^*}
 C^*_{\mathrm{cts}}(\mathcal B_\bullet;\bR).
\]

For later use, consider the right $G$-equivariant simplicial map
\[
 \Phi:\mathcal E_\bullet\longrightarrow E_\bullet G,\qquad
 (\gamma_1,\ldots,\gamma_n;f)\longmapsto(h_0,\ldots,h_n),
\]
where $h_i=(\gamma_{i+1}\cdots\gamma_nf)(v_i)$. It descends to a map
$\varepsilon:\mathcal B_\bullet\to\mathrm B_\bullet G$. In inhomogeneous
coordinates it is given by
\[
 \varepsilon_n(\gamma_1,\ldots,\gamma_n;[f])
 =(h_0h_1^{-1},\ldots,h_{n-1}h_n^{-1}).
\]
The graph of $\Phi$ induces a section
$s:\mathcal B_\bullet\to\mathcal Z_\bullet$ of $\pi_{\mathcal B}$ with
$\pi_Gs=\varepsilon$. Thus $\varepsilon^*=s^*\pi_G^*$ is a
quasi-isomorphism, as desired.
\end{proof}

This completes the first part of the proof of \Cref{vanEst}, since
we obtain natural equivalences of underlying cochain complexes
\[
 \begin{aligned}
 R\Gamma(BG;\mathscr L_{\mathrm{CE}})
 &\simeq R\Gamma(BG;\mathscr L_{\mathrm{BS}})\\
 &\simeq C^*_{\mathrm{cts}}(\mathcal B_\bullet;\bR)\\
 &\simeq C^*_{\mathrm{cts}}(G;\bR).
 \end{aligned}
\]

It remains to identify evaluation at the basepoint with the van Est
homomorphism. In the simplicial replacement, evaluation at the object
$[0]\in\mathcal C_\Gamma$ is induced by the inclusion of the identity
chains at $[0]$. This inclusion $X_\bullet\to\operatorname{diag}W$
lifts to $\operatorname{diag}U$ by taking, in degree $r$, the identity
chain at $[0]$, the element of $K_r(0)$ represented by the unique map
$[r]\to[0]$ and $e_r\in H_r$, and the identity in each of the $H_r$
factors. Under the other augmentation of the double bar construction,
this lift gives the simplicial map
\[
 \iota:X_\bullet\longrightarrow\mathcal B_\bullet,\qquad
 [f]\longmapsto(e,\ldots,e;[f]).
\]
The composite $\varepsilon\iota$ is precisely vertex evaluation:
\[
 \mathrm{ev}_n([f])=
 (f(v_0)f(v_1)^{-1},\ldots,f(v_{n-1})f(v_n)^{-1}).
\]
Consequently, evaluation at the basepoint is identified with the
composite in the derived category
\[
 C^*_{\mathrm{cts}}(G;\bR)
 \xrightarrow{\mathrm{ev}^*}C^*_{\mathrm{cts}}(X_\bullet;\bR)
 \xleftarrow{\simeq}\Omega^*_{\mathrm{cts}}(X_\bullet)
 \xleftarrow[\simeq]{\eta_0}C^*_{\mathrm{CE}}(\mathfrak g).
\]
This is the continuous-cohomology description of the van Est
homomorphism (cf. \cite[Proposition~4.2 and Remark~4.3]{MR1317127}), with the right-invariant Lie algebra convention of \Cref{sec:ce-coefficients}.

We also record the compatibility with the comparison from topological to discrete group cohomology.
\begin{prop}\label{prop:comparison-maps}
Under \Cref{hyp}, the map induced by the unit $\underline{\bR}\to\mathscr L_{\mathrm{CE}}$ and \Cref{vanEst} defines a comparison map
\[
 H^*(BG;\bR)\longrightarrow H^*_{\mathrm{cts}}(G;\bR).
\]
It is a homomorphism of graded algebras and the following diagram commutes:
\[
 \begin{tikzcd}[column sep=large]
 H^*(BG;\bR)\arrow[r]\arrow[dr,"(BG^\delta\to BG)^*"'] & H^*_{\mathrm{cts}}(G;\bR)\arrow[d]\\
 & H^*(BG^\delta;\bR).
 \end{tikzcd}
\]
The right vertical map is the inclusion of continuous into all group cochains on cohomology.
\end{prop}
\begin{proof}
Write $D_\bullet=\operatorname{diag}\mathrm B_\bullet\Gamma_\bullet$ and let $p:\mathcal B_\bullet\to D_\bullet$ forget the $X_\bullet$-coordinate. The proof of \Cref{prop:derived-sections-bar} is natural in the simplicial $\Gamma_\bullet$-space $X_\bullet$ and applies also when $X_\bullet=\pt$. The projections $\Delta[q]\times X_\bullet\to\Delta[q]$ induce the unit after identifying $\Omega^*_{\mathrm{cts}}(\Delta[q])\simeq\bR$. Consequently the comparison map is $(\varepsilon^*)^{-1}p^*$ on cohomology, since $|D_\bullet|\simeq BG$. Both $p^*$ and $\varepsilon^*$ are induced by maps of simplicial spaces, so they preserve cup products on continuous cohomology.

There is a map $\iota_\delta:\mathrm B_\bullet G^\delta\to\mathcal B_\bullet$ given by constant smooth simplices in the $\Gamma_\bullet$ factors and the constant basepoint $[e]$ in $X_\bullet$. The composite $p\iota_\delta$ realizes the map $BG^\delta\to BG$, and $\varepsilon\iota_\delta$ is the ordinary map from the discrete to the topological bar construction by the formula for $\varepsilon$. Thus $\iota_\delta^*p^*$ is the usual comparison and $\iota_\delta^*\varepsilon^*$ is the inclusion of continuous into all cochains on cohomology, which proves the assertion.
\end{proof}

\section{Nonabelian Poincar\'e duality with a homotopy-coherent \texorpdfstring{$\Diff(M)$}{Diff(M)}-action}
\label{sec:coherent-NAPD}

We now specialize to the case where $G=\Diff(M)$ for a closed smooth $n$-manifold $M$. Recall that in this case we denote $\mathscr L_{\mathrm{CE}}$ by $\mathscr L_{\mathrm{GF}}$, whose fiber at the basepoint is $C^*_{\mathrm{GF}}(\Vect(M))$. By \Cref{vanEst},
\[
 R\Gamma(\BDiff(M);\mathscr L_{\mathrm{GF}})
 \simeq C^*_{\mathrm{cts}}(\Diff(M);\bR).
\]
Our first goal is to give a similar interpretation of the other side of the main theorem (\Cref{thm:main-zigzag}). Recall that $\mathcal S(M)$ is the space of sections of the bundle
\[
 Y_M:=\FrGL(M)\times_{\GL_n(\bR)}Y_n\longrightarrow M.
\]
We shall construct an $\infty$-local coefficient system
\[
 \mathscr L_{\mathrm{Sect}}\in
 \operatorname{Fun}(\Pi_\infty\BDiff(M),\mathsf{CDGA}_{\bR})
\]
whose fiber at the basepoint is a cdga model for the real singular cochains of $\mathcal S(M)$, and show that
\[
 R\Gamma(\BDiff(M);\mathscr L_{\mathrm{Sect}})
 \simeq C^*_{\mathrm{Sing}}(\mathcal S(M)\hcoker\Diff(M);\bR).
\]
Consequently, the main theorem reduces to comparing $\mathscr L_{\mathrm{GF}}$ and $\mathscr L_{\mathrm{Sect}}$.

To retain the coherence of the diffeomorphism action, we first construct an $\infty$-functor
\[
 \mathcal F_{\mathrm{Sect}}:\mathsf{Mfld}_n\longrightarrow\mathsf{CDGA}_{\bR}
\]
from the $\infty$-category of smooth $n$-manifolds without boundary and embeddings. For closed $M$, the local coefficient system $\mathscr L_{\mathrm{Sect}}$ is its restriction to the single object $M$ with its automorphism group $\Diff(M)$.

We then use the cohomological formulation of nonabelian Poincar\'e duality in \cite{MR4536901} to show that this functor, on manifolds admitting finite good covers, is the left Kan extension of its restriction to the full subcategory spanned by $\bR^n$. This gives the desired homotopy-coherent $\Diff(M)$-equivariant version of nonabelian Poincar\'e duality.

\subsection{The functor \texorpdfstring{$\mathcal F_{\mathrm{Sect}}$}{FSect} and its associated local coefficient systems}

\begin{defn}\label{def:Th-Sect}
For a topological space $Z$, let $\Sing_\bullet(Z)$ be the simplicial space of singular simplices with compact-open topology and let $\Sing_\bullet(Z)^\delta$ be the underlying simplicial set. We assign to $Z$ the cdga (see also Thom--Sullivan forms in \cite[Part C of Section~0]{MR4536901})
\[
 \Th^*(Z):=\Omega^*_{\mathrm{cts}}(\Sing_\bullet(Z)^\delta).
\]
\end{defn}
For a paracompact space $Z$ having the homotopy type of an open subset of a Fr\'echet space, Segal's theorem (\cite[Corollary to Theorem~1.6]{MR1295578}) also shows that the natural map $\Omega^*_{\mathrm{cts}}(\Sing_\bullet(Z))\to\Th^*(Z)$ is a quasi-isomorphism. We use the discrete singular model throughout.

By \Cref{BSderham}, integration gives a natural quasi-isomorphism
$\Th^*(Z)\to C^*_{\mathrm{Sing}}(Z;\bR)$ of cochain complexes.
In particular, $\Th^*(-)$ sends weak homotopy equivalences to
quasi-isomorphisms and determines a functor
\[
 \Th^*:\mathsf{Spaces}^{\mathrm{op}}\longrightarrow
 \mathsf{CDGA}_{\bR}.
\]
This is the smooth forms version of the usual Thom--Sullivan
cochains: inclusion of polynomial forms into smooth forms gives a
natural quasi-isomorphism by integration. We shall use their standard
interpretation as the cotensor of $\bR$ by the space $Z$, i.e.,
\[
 \Th^*(Z)\simeq \lim_{\Pi_\infty Z}\underline{\bR}
\]
in $\mathsf{CDGA}_{\bR}$.

For an $n$-manifold $U$ without boundary, let $\mathcal S(U)$ be the
space of all continuous sections of $Y_U\to U$, with the compact-open
topology.
An embedding $f:U\to V$ identifies $Y_U$ with $f^*Y_V$ and hence induces
restriction of sections
\[
 f^*:\mathcal S(V)\longrightarrow\mathcal S(U).
\]
To retain the coherence, let $f:\Delta^q\to\Emb(U,V)$ be a family
of embeddings, where the embedding space is equipped with its smooth
compact-open topology. We have a continuous map
\[
 \Delta^q\times\mathcal S(V)\longrightarrow\mathcal S(U),
 \qquad (t,s)\longmapsto f_t^*s.
\]
Write $K_{\mathrm{Sect}}(U)=\Sing_\bullet\mathcal S(U)$ for the singular complex. The family $f$ defines a simplicial map
\[
 F_f:\Delta[q]\times K_{\mathrm{Sect}}(V)\longrightarrow K_{\mathrm{Sect}}(U),
\]
which sends $(\theta,\sigma)$ in degree $r$ to the singular simplex $u\mapsto f_{\theta_*(u)}^*\sigma(u)$, where $\theta:[r]\to[q]$ and $\sigma:\Delta^r\to\mathcal S(V)$.

To organize these maps, we use the same model of the manifold $\infty$-category for the two local-to-global comparisons. Let $\mathsf M_q$ be the ordinary category of smooth $n$-manifolds without boundary and smooth $\Delta^q$-families of embeddings, with pointwise composition. Restriction in the parameter defines a simplicial diagram of ordinary categories, and we form its Grothendieck construction
\[
 \mathcal C_{\mathsf M}=\int_{\Delta^{\mathrm{op}}}\mathsf M_\bullet.
\]
An arrow $(\alpha,f):(q,U)\to(p,V)$ consists of $\alpha:[p]\to[q]$ and a smooth family $f:\Delta^p\times U\to V$ of embeddings. Its composition with $(\beta,g):(p,V)\to(r,W)$ is $(\alpha\beta,g\circ\beta^*f)$. Let $W_{\mathrm{par}}$ be the arrows for which the embedding family is the identity. We use the model
\begin{equation}\label{eq:mfld-model}
 \mathsf{Mfld}_n=\mathcal C_{\mathsf M}[W_{\mathrm{par}}^{-1}].
\end{equation}
Localizing at the parameter-change arrows computes the colimit in $\mathsf{Cat}_\infty$ of the simplicial diagram $\mathsf M_\bullet$ (the dual of \cite[Corollary~3.3.4.3]{LurieHTT}). 

On $\mathcal C_{\mathsf M}$, assign to $(q,U)$ the cdga
\[
 C_q(U)=\Omega^*_{\mathrm{cts}}(\Delta[q]\times K_{\mathrm{Sect}}(U)^\delta).
\]
For $(\alpha,f):(q,U)\to(p,V)$, take pullback along the simplicial map
\[
 \Delta[p]\times K_{\mathrm{Sect}}(V)^\delta\longrightarrow
 \Delta[q]\times K_{\mathrm{Sect}}(U)^\delta,\qquad
 (\theta,\sigma)\longmapsto(\alpha\theta,F_f(\theta,\sigma)).
\]
These pullbacks define a functor, by $(g_t\circ f_t)^*=f_t^*g_t^*$ and compatibility with parameter changes. As in \Cref{prop:2}, the parameter-change maps induce quasi-isomorphisms since $\Delta[q]$ contracts to a vertex. Thus, by (\ref{eq:mfld-model}), we obtain the $\infty$-functor
\[
 \mathcal F_{\mathrm{Sect}}:\mathsf{Mfld}_n\longrightarrow
 \mathsf{CDGA}_{\bR},\qquad U\longmapsto\Th^*(\mathcal S(U)).
\]
Recall that the goal was to construct $\mathcal F_{\mathrm{Sect}}$ so that for a closed $M$, the local coefficient system $\mathscr L_{\mathrm{Sect}}$ is its restriction to the single object $M$ with its automorphism group $\Diff(M)$.
\begin{defn}
    Let $M$ be a closed smooth $n$-manifold and let $G=\Diff(M)$ (or an open subgroup thereof). The functor $\mathcal C_\Gamma\to\mathcal C_{\mathsf M}$ taking $[q]$ to $(q,M)$ and $(\alpha,c)$ to the corresponding family of diffeomorphisms induces, after localization, a functor
\[
i_M:\Pi_\infty BG\longrightarrow\mathsf{Mfld}_n.
\]
We define the \(\infty\)-local coefficient system
\[
\mathscr L_{\mathrm{Sect}}:=i_M^*\mathcal F_{\mathrm{Sect}},
\]
whose fiber at the basepoint is \(\operatorname{Th}^*(\mathcal S(M))\).
\end{defn}
For a diffeomorphism $g\in G$, pullback of sections is $g^*s=g^{-1}\cdot s$, where the left action is induced by the action of diffeomorphisms on the frame bundle. The restriction of $\mathcal F_{\mathrm{Sect}}$ is therefore modeled on $\mathcal C_\Gamma$ by the same construction as $\mathcal A_{\mathrm{BS}}$, now with the simplicial $\Gamma_\bullet$-space $K_{\mathrm{Sect}}(M)^\delta$ in place of $X_\bullet$.

\begin{prop}\label{prop:sect-pushforward}
Let
$
    \pi:\mathcal S(M)\hcoker G\longrightarrow BG
$
be the Borel projection. Then, we have
\[
    R\Gamma(BG;\mathscr L_{\mathrm{Sect}})
    \simeq \Th^*(\mathcal S(M)\hcoker G).
\]
\end{prop}

\begin{proof}
It is straightforward to identify
$\mathscr L_{\mathrm{Sect}}\simeq R\pi_*\underline{\bR}$.
Indeed, the pointwise formula for right Kan extension identifies
$(R\pi_*\underline{\bR})(b)$ with $\Th^*(\pi^{-1}(b))$, where
$\pi^{-1}(b)$ denotes the homotopy fiber. Transport along a path in
$BG$ is given on cochains by pullback along inverse transport on the
fibers. For the Borel projection, this is precisely the action defining
$\mathscr L_{\mathrm{Sect}}$: a family of diffeomorphisms acts on
cochains by pullback along its inverse action on sections.
Writing $E=\mathcal S(M)\hcoker G$, composition of right Kan extensions
along $E\to BG\to *$ therefore gives
\[
 R\Gamma(BG;\mathscr L_{\mathrm{Sect}})
 \simeq R\Gamma(BG;R\pi_*\underline{\bR})
 \simeq R\Gamma(E;\underline{\bR})
 \simeq \Th^*(E).
\]
Under this identification, the unit induces pullback along $\pi$.

We can also compute these derived global sections explicitly using
our model $\mathcal C_\Gamma$ for $BG$. Put
$K_\bullet=K_{\mathrm{Sect}}(M)^\delta$. By the construction of
$\mathscr L_{\mathrm{Sect}}$ and \Cref{prop:derived-sections-bar},
we have
\[
\begin{aligned}
 R\Gamma(BG;\mathscr L_{\mathrm{Sect}})
 &\simeq \operatorname*{holim}_{[q]\in\mathcal C_\Gamma}
       \Omega^*_{\mathrm{cts}}(\Delta[q]\times K_\bullet)\\
 &\simeq C^*\bigl(\operatorname{diag}
       \mathrm B_\bullet(*,\Gamma_\bullet,K_\bullet);\bR\bigr)\\
 &\simeq \operatorname{Tot}_{p,q}
       \operatorname{Map}(\Gamma_q^p\times K_q,\bR).
\end{aligned}
\]
The diagonal bar construction models $E$, since
$\Gamma_\bullet\to\Sing_\bullet(G)^\delta$ is a weak equivalence and the
action on $K_\bullet=\Sing_\bullet(\mathcal S(M))^\delta$ is the
restriction of the singular action. Thus the last line gives an
explicit cochain model for $\Th^*(\mathcal S(M)\hcoker G)$.
\end{proof}

\subsection{Nonabelian Poincar\'e duality as a left Kan extension}

Let $j:\mathsf{Euc}_n\to\mathsf{Mfld}_n$ be the inclusion of the
full subcategory spanned by $\bR^n$. Recall that the inclusions
\[
 \GL_n(\bR)\longrightarrow\Diff(\bR^n)\longrightarrow
 \Emb(\bR^n,\bR^n)
\]
are homotopy equivalences in the smooth compact-open topology
(see \cite[Proposition~2.6 and Corollary~2.7]{AyalaFrancisPrimer}). The disk-embedding comparisons hold also for smooth parameter families: on a compact parameter space one first shrinks the source of the embeddings into coordinate neighborhoods by precomposition, then straightens there by rescaling to the derivative at the origin. Both operations can be made smoothly in the parameter, using a common small radius on compact parameter spaces. The same shrinking and straightening applies to families with a prescribed derivative. Thus the usual weak equivalences with the frame spaces are valid in the model (\ref{eq:mfld-model}).
In particular,
\[
 \mathsf{Euc}_n\simeq\Pi_\infty\BDiff(\bR^n)
 \simeq\Pi_\infty B\GL_n(\bR).
\]
Let $\mathscr A_n$ denote the local coefficient system on $B\GL_n(\bR)$
associated with the action on $\Th^*(Y_n)$.

\begin{prop}\label{prop:sect-lan}
Under the above identification, $j^*\mathcal F_{\mathrm{Sect}}\simeq
\mathscr A_n$. Moreover, the counit
\[
 \operatorname{Lan}_j(j^*\mathcal F_{\mathrm{Sect}})
 \longrightarrow\mathcal F_{\mathrm{Sect}}
\]
is an equivalence on manifolds admitting finite good covers.
\end{prop}

\begin{proof}
The standard trivialization of the frame bundle identifies
$\mathcal S(\bR^n)$ with $\Map(\bR^n,Y_n)$. Evaluation at the origin
is a $\GL_n(\bR)$-equivariant homotopy equivalence with $Y_n$, since
the linear contraction of $\bR^n$ to the origin commutes with the
linear group action. This gives the first assertion.

For an $n$-manifold $U$, taking the derivative at the origin identifies
$\Emb(\bR^n,U)$, up to equivariant weak equivalence, with $\FrGL(U)$.
It follows that the forgetful functor
\[
 \mathsf{Euc}_n/U\longrightarrow\mathsf{Euc}_n
\]
is identified with the tangent classifier
$\tau_U:\Pi_\infty U\to\Pi_\infty B\GL_n(\bR)$ (see
\cite[Corollary~2.31]{AyalaFrancisPrimer}). Thus the pointwise formula
for left Kan extension gives
\[
 (\operatorname{Lan}_j\mathscr A_n)(U)
 \simeq\colim_{\Pi_\infty U}\tau_U^*\mathscr A_n.
\]
Under this identification the counit is the map induced by evaluation
of sections: for $x\in U$, evaluation gives
$\Th^*(Y_{U,x})\to\Th^*(\mathcal S(U))$. Equivalently, on an embedded
disk this map is restriction of sections followed, on section spaces,
by evaluation at the origin. These maps give the coherent cocone
whose colimit map is the counit. Since $Y_n$ is $2n$-connected, the
cohomological nonabelian Poincar\'e duality theorem
(\cite[Proposition~1.2.8 and Theorem~1.4.6]{MR4536901}) identifies this map with an equivalence for $U$ admitting a finite good cover. 
\end{proof}

In particular, restricting the counit to the automorphisms of a closed
$n$-manifold $M$ gives an equivalence of local coefficient systems
\begin{equation}\label{eq:sect-coherent-lan}
 \mathscr L_{\mathrm{Sect}}\simeq
 i_M^*\operatorname{Lan}_j\mathscr A_n.
\end{equation}
This is the coherent version of nonabelian Poincar\'e duality we need.
The point of establishing the comparison as a natural transformation
on $\mathsf{Mfld}_n$ is that compatibility with the entire coherent
$\Diff(M)$-action follows by restriction.

\section{The proof of the main theorem}
\label{sec:proof-main}

In the previous section we showed that $\mathscr L_{\mathrm{Sect}}$
is obtained, for closed manifolds, by restricting the left Kan
extension of $j^*\mathcal F_{\mathrm{Sect}}$, where
$j:\mathsf{Euc}_n\to\mathsf{Mfld}_n$ is the inclusion of the full
subcategory spanned by $\bR^n$. We shall establish the analogous
statement for $\mathscr L_{\mathrm{GF}}$ by revisiting the fundamental
map of Bott--Segal \cite[Section~4]{MR645730}. The cosheaf property
of Gelfand--Fuks cochains then reduces the comparison of the two
manifold functors to their restrictions to $\mathsf{Euc}_n$. We use
the equivariant comparison of Hennion--Kapranov on these restrictions
and globalize by left Kan extension.

\subsection{The Bott--Segal fundamental map and the functor \texorpdfstring{$\mathcal F_{\mathrm{GF}}$}{FGF}}

We want to construct an $\infty$-functor
\[
 \mathcal F_{\mathrm{GF}}:\mathsf{Mfld}_n\longrightarrow
 \mathsf{CDGA}_{\bR}
\]
whose restriction to $M$ and its diffeomorphisms recovers the local
coefficient system $\mathscr L_{\mathrm{GF}}$ on $BG$. Following Bott and
Segal \cite[\S4]{MR645730}, write $A(U)=C^*_{\mathrm{GF}}(\Vect(U))$,
where $\Vect(U)$ is the Lie algebra of all smooth vector fields on $U$
with the smooth compact-open topology. An immersion $h:U\to V$ between
$n$-manifolds pulls vector fields back by
\[
 (h^*X)(x)=(D_xh)^{-1}X(h(x)).
\]
Precomposition with $h^*$ gives the cochain map $A(h):A(U)\to A(V)$.

Now let $f:P\times U\to V$ be a smooth family of immersions and write
$f_p(x)=f(p,x)$. Bott and Segal associate to $f$ the fundamental map
\[
 \widetilde f:A(U)\longrightarrow\Omega^*(P;A(V)).
\]
Here $\Omega^*(P;A(V))$ is the total cdga of smooth forms on $P$ with
coefficients in $A(V)$. In bidegree $(r,s)$, evaluation on $r$ tangent
vectors to $P$ gives a continuous alternating $s$-cochain on $\Vect(V)$,
with smooth joint evaluation in the parameter and all arguments.

The variation of $f_p$ in the direction $v\in T_pP$ gives a vector
field $\omega_p(v)$ on $U$, defined by
\[
 \omega_p(v)(x)=(D_xf_p)^{-1}D_p(f(-,x))(v).
\]
Thus $\omega$ is a $\Vect(U)$-valued one-form on $P$. For $a\in A^k(U)$
the fundamental map is given by
\begin{equation}\label{eq:BS-fundamental-map}
 (\widetilde f a)_p\bigl((v_1,X_1),\ldots,(v_k,X_k)\bigr)
 =a\bigl(f_p^*X_1-\omega_p(v_1),\ldots,f_p^*X_k-\omega_p(v_k)\bigr),
\end{equation}
where $v_i\in T_pP$ and $X_i\in\Vect(V)$. Its restriction to $p$ is
$A(f_p)$. In Bott and Segal's notation, this substitution amounts to a formula which is
applying $\exp(-i(\omega))$ to $a$ and then applying $A(f_p)$ to the
cochain coefficients at $p$. 

For a path $f_t$, writing
$\omega=\xi_t\,dt$ gives
\[
 \widetilde f(a)=A(f_t)(a)-dt\wedge A(f_t)(i_{\xi_t}a).
\]

To construct $\mathcal F_{\mathrm{GF}}$ we therefore extend $\widetilde f$ to a map
\[
 T_f:\Omega^*(P;A(U))\longrightarrow\Omega^*(P;A(V)).
\]
Consider $\widehat f:P\times U\to P\times V$ given by
$\widehat f(p,x)=(p,f_p(x))$. A vector field on $P\times V$ is
\emph{projectable over $P$} if its component tangent to $P$ depends
only on $p$. It thus has the form $(v(p),X_p(y))$, where $v$ is a
vector field on $P$ and $X_p$ is a smooth family of vector fields on
$V$. Pullback along $\widehat f$ acts on these fields at $p$ by
\[
 (v,X)\longmapsto\bigl(v,f_p^*X-\omega_p(v)\bigr).
\]
Evaluating a form in $\Omega^*(P;A(U))$ on the resulting pairs defines
$T_f$. It fixes forms pulled back from $P$ and agrees with
$\widetilde f$ on $A(U)$. Pullback preserves the bracket of projectable
fields and their projection to $TP$, so $T_f$ commutes with the total
differential. For a second family $g:P\times V\to W$ and a change of
parameters $u:Q\to P$, functoriality of pullback gives
\[
 T_{g\circ f}=T_g T_f,\qquad
 u^* T_f=T_{u^*f}\,u^*,
\]
where $(g\circ f)_p=g_p\circ f_p$.

We now apply this construction to the families of embeddings in the Grothendieck construction
$\mathcal C_{\mathsf M}$ which after localization is our model for $\mathsf{Mfld}_n$. 

\begin{defn}To $(q,U)$ assign
$A_q(U)=\Omega^*(\Delta^q;A(U))$, and to an arrow
$(\alpha,f):(q,U)\to(p,V)$ assign the composite
\[
 A_q(U)\xrightarrow{\alpha^*}A_p(U)\xrightarrow{T_f}A_p(V).
\]
The two identities above give functoriality. The inclusion of constant
cochains $A(U)\to A_q(U)$ is a quasi-isomorphism by contraction of
$\Delta^q$ to its first vertex. These inclusions commute with
$\alpha^*$, so every parameter-change arrow induces a quasi-isomorphism.
Localizing as in \eqref{eq:mfld-model} gives the desired $\infty$-functor
\[
 \mathcal F_{\mathrm{GF}}:\mathsf{Mfld}_n\longrightarrow
 \mathsf{CDGA}_{\bR}
\]
with $\mathcal F_{\mathrm{GF}}(U)\simeq A(U)$.
\end{defn}
\begin{prop}\label{prop:gf-restriction}
Let $i_M:\Pi_\infty BG\to\mathsf{Mfld}_n$ be the functor induced by
viewing each smooth family of diffeomorphisms of $M$ as a family of
self-embeddings. Then $i_M^*\mathcal F_{\mathrm{GF}}\simeq
\mathscr L_{\mathrm{GF}}$.
\end{prop}
\begin{proof}
Right translation identifies $A_q(M)$ with
$\Omega^*(\Delta^q\times G)^G$ as in \Cref{sec:ce-coefficients}.
For a smooth family $c:\Delta^p\to G$, put $c_t=c(t)$ and let
$\omega$ be the one-form associated to $(t,x)\mapsto c_t(x)$.
In right-invariant coordinates the differential of
$F_c(t,h)=(t,c_t^{-1}h)$ sends $(v,X)$ to
$(v,c_t^*X-\omega_t(v))$, as one sees by differentiating
$c_t\circ(c_t^{-1}h)=h$. This is precisely the substitution defining
$T_c$. Thus on each arrow $(\alpha,c)$ of $\mathcal C_\Gamma$ the two
diagrams give $T_c\alpha^*=F_c^*\alpha^*=H_{\alpha,c}^*$. Their
localizations therefore define the same local coefficient system.
\end{proof}

\subsection{The local-to-global property and the proof of the main theorem}

In the previous section, we formulated nonabelian Poincar\'e
duality in a way that retains the homotopy-coherent action of
$\Diff(M)$. We now establish a similar version of the
local-to-global description of Gelfand--Fuks cochains due to
Hennion--Kapranov \cite[Theorem~1.5.4, Corollary~1.5.5 and
Proposition~1.5.6]{MR4536901}. As before, let
$j:\mathsf{Euc}_n\to\mathsf{Mfld}_n$ be the inclusion of the full
subcategory spanned by $\bR^n$.

\begin{prop}\label{prop:gf-lan}
The counit
\[
 \operatorname{Lan}_j(j^*\mathcal F_{\mathrm{GF}})
 \longrightarrow \mathcal F_{\mathrm{GF}}
\]
is an equivalence on manifolds admitting finite good covers.
\end{prop}

\begin{proof}
As in the proof of \Cref{prop:sect-lan}, the forgetful functor
$\mathsf{Euc}_n/U\to\mathsf{Euc}_n$ is identified with the tangent
classifier $\tau_U:\Pi_\infty U\to\Pi_\infty B\GL_n(\bR)$. Thus,
by the pointwise formula for left Kan extension, we have
\[
 \bigl(\operatorname{Lan}_j(j^*\mathcal F_{\mathrm{GF}})\bigr)(U)
 \simeq
 \operatorname*{colim}_{\Pi_\infty U}
 \tau_U^*(j^*\mathcal F_{\mathrm{GF}}).
\]
Under this identification, the counit is induced by the maps
\[
 C^*_{\mathrm{GF}}(\Vect(\bR^n))
 \longrightarrow C^*_{\mathrm{GF}}(\Vect(U))
\]
associated with embedded disks in $U$, with the coherence given
by the fundamental map.

To see that the source of the counit satisfies \v{C}ech
codescent, let $\{U_i\}_{i\in I}$ be an open cover of $U$.
The fundamental $\infty$-groupoid $\Pi_\infty U$ is the
colimit of the \v{C}ech diagram
\[
 [p]\longmapsto
 \coprod_{i_0,\ldots,i_p}\Pi_\infty U_{i_0\cdots i_p}.
\]
Moreover, the tangent classifier of each intersection
$U_{i_0\cdots i_p}$ is the restriction of $\tau_U$.
Thus, by composition of colimits, the colimit of the
corresponding \v{C}ech diagram of
$\operatorname{Lan}_j(j^*\mathcal F_{\mathrm{GF}})$
is identified with
\[
 \operatorname*{colim}_{\Pi_\infty U}
 \tau_U^*(j^*\mathcal F_{\mathrm{GF}}).
\]
On the other hand, by \cite[Theorem~1.5.4 and
Corollary~1.5.5]{MR4536901}, the restriction of
$\mathcal F_{\mathrm{GF}}$ to the open sets of $U$
also satisfies \v{C}ech codescent in
$\mathsf{CDGA}_{\bR}$.

Since $j$ is fully faithful, the counit is an equivalence
on disks. Taking a finite good cover of $U$, the counit
therefore induces a levelwise equivalence between the
two \v{C}ech diagrams. Passing to their colimits proves
the assertion.
\end{proof}

In particular, for a closed manifold $M$,
\Cref{prop:gf-restriction,prop:gf-lan} give
\[
 \mathscr L_{\mathrm{GF}}\simeq
 i_M^*\operatorname{Lan}_j(j^*\mathcal F_{\mathrm{GF}}),
\]
which is the analogue of (\ref{eq:sect-coherent-lan}).

It remains to compare the restrictions of
$\mathcal F_{\mathrm{GF}}$ and $\mathcal F_{\mathrm{Sect}}$ to
$\mathsf{Euc}_n$. Recall that Taylor expansion at the origin
induces a quasi-isomorphism
\[
 C^*_{\mathrm{CE}}(W_n)\longrightarrow
 C^*_{\mathrm{GF}}(\Vect(\bR^n))
\]
by \cite[Theorem~1.5.2]{MR4536901}. For a smooth family of linear
transformations $c:\Delta^q\to\GL_n(\bR)$, the one-form $\omega$
in the fundamental map takes values in linear vector fields,
\[
 \omega_t(v)(x)=c(t)^{-1}D_tc(v)x.
\]
Taylor expansion therefore intertwines the fundamental maps for
formal and smooth vector fields. In particular, the maps
\[
 \Omega^*(\Delta^q)\otimes C^*_{\mathrm{CE}}(W_n)
 \longrightarrow A_q(\bR^n)
\]
are compatible with the parametrized transport maps and are
quasi-isomorphisms, as one sees by restricting to a vertex. Here the algebraic tensor product suffices because continuous
cochains on $W_n$ factor through finite jet spaces. The linear
group action preserves these finite-dimensional spaces, and
contraction with linear vector fields preserves finite jet
dependence. Consequently, the parametrized transport is defined
on the algebraic tensor product above.

Thus $j^*\mathcal F_{\mathrm{GF}}$ is identified with the local
coefficient system over $B\GL_n(\bR)$ with fiber
$C^*_{\mathrm{CE}}(W_n)$ and transport given by the fundamental map.

This is precisely the coherent action on
$C^*_{\mathrm{CE}}(W_n)$ considered by Hennion--Kapranov:
their parametrized action is determined by the ordinary linear
action and contraction with linear vector fields
\cite[Proposition~1.3.11, (1.3.12) and the discussion preceding
Proposition~1.5.6]{MR4536901}. Indeed, in our convention the
infinitesimal contraction in the direction $\xi$ is contraction
by the vector field $x\mapsto-\xi x$, as in the fundamental map.
On the section-space side, their coherent action is the one
induced by the action of $\GL_n(\bR)$ on $Y_n$.

Hence, after restriction from $\GL_n(\bC)$ to $\GL_n(\bR)$,
\cite[Theorem~1.5.10]{MR4536901} gives an equivalence
\[
 j^*\mathcal F_{\mathrm{GF},\bC}
 \simeq j^*\mathcal F_{\mathrm{Sect},\bC}
\]
in $\operatorname{Fun}(\Pi_\infty B\GL_n(\bR),
\mathsf{CDGA}_{\bC})$, where the subscript $\bC$ denotes
extension of scalars. As explained in the last paragraph of
Section~1.5.F of \cite{MR4536901}, this comparison is compatible
with the real structures in the homotopy category. We fix such
a comparison.

Since extension of scalars preserves colimits, the left Kan
extension comparisons of \Cref{prop:sect-lan,prop:gf-lan}
also hold after complexification. We therefore obtain
\[
 \mathcal F_{\mathrm{GF},\bC}
 \simeq\operatorname{Lan}_j(j^*\mathcal F_{\mathrm{GF},\bC})\\
 \simeq\operatorname{Lan}_j(j^*\mathcal F_{\mathrm{Sect},\bC})\\
 \simeq\mathcal F_{\mathrm{Sect},\bC}
\]
on manifolds admitting finite good covers. This comparison
is still compatible with the real structures, since twisting
the scalar structure by complex conjugation commutes with left
Kan extension. For a closed manifold $M$, restriction along
$i_M$ gives an equivalence
\[
 \mathscr L_{\mathrm{GF}}\otimes_{\bR}\bC
 \simeq
 \mathscr L_{\mathrm{Sect}}\otimes_{\bR}\bC.
\]

For our purposes, it suffices to descend this equivalence
additively. After forgetting to underlying real cochain complexes,
the image of the projector $(1+\sigma)/2$ on
$\mathscr L\otimes_{\bR}\bC$, where $\sigma$ is complex conjugation,
is identified with $\mathscr L$. Since the above equivalence
intertwines these projectors in the homotopy category, we obtain
an equivalence of local coefficient systems valued in real cochain
complexes,
\[
 \mathscr L_{\mathrm{GF}}\simeq\mathscr L_{\mathrm{Sect}}.
\]
This equivalence preserves the unit maps, since the complex
cdga comparison does. We do not need descent in the category
of cdgas itself.

Taking derived global sections and applying \Cref{vanEst} and
\Cref{prop:sect-pushforward}, we have
\[
\begin{aligned}
C^*_{\mathrm{cts}}(G;\bR)
&\simeq R\Gamma(BG;\mathscr L_{\mathrm{GF}})
 \simeq R\Gamma(BG;\mathscr L_{\mathrm{Sect}})\\
&\simeq \operatorname{Th}^*(\mathcal S(M)//G)\\
&\simeq C^*_{\mathrm{Sing}}
       (\mathcal S(M)//G;\bR).
\end{aligned}
\]
These are equivalences of underlying real cochain complexes. The
same argument applies after restriction to an open subgroup of
$\Diff(M)$, since it satisfies \Cref{hyp}. By compatibility with the
unit maps and \Cref{prop:comparison-maps,prop:sect-pushforward}, the
comparison from $H^*(BG;\bR)$ is identified with pullback along the
Borel projection, independently of the choice of disk-local
comparison. This proves the main theorem for closed manifolds.

\begin{proof}[Proof of \Cref{Cor:1}]
The fiber of the Borel projection is $\mathcal S(M)$, which is $n$-connected by obstruction theory since $Y_n$ is $2n$-connected and $M$ has dimension $n$. Thus the Borel projection is $(n+1)$-connected, so its pullback is an isomorphism in degrees at most $n$ and an injection in degree $n+1$. The corollary follows by the compatibility with the comparison map just established.
\end{proof}

\begin{rem}[The circle]
For $M=\bS^1$, $Y_1\simeq\bS^3$. The tangent trivialization given by the unit velocity field is rotation-equivariant, and $\mathrm{SO}_2(\bR)\hookrightarrow\Diff_+(\bS^1)$ is a homotopy equivalence. Thus the homotopy quotient in \Cref{thm:main-zigzag} is equivalent to the homotopy quotient of the free loop space $L\bS^3$ by the rotation action. The usual circle-equivariant free-loop model (see \cite{BurgheleaViguePoirrier1985}) is
\[
 (\bR[u,\bar x]\otimes\Lambda(x),d),\qquad
 |u|=|\bar x|=2,\quad |x|=3,\quad dx=u\bar x,
\]
with $du=d\bar x=0$. Its cohomology is $\bR[u,\bar x]/(u\bar x)$, recovering additively the calculation of Haefliger recalled in the introduction.
\end{rem}

\begin{rem}[Manifolds with boundary]
Although we restrict to closed manifolds, the following describes a possible route to a relative theorem. Let $M$ be compact with boundary, $U=\operatorname{int}(M)$, and write $\Diff_\partial(M)$ and $\Vect_\partial(M)$ for the diffeomorphisms and vector fields that are respectively the identity and zero in a neighborhood of the boundary. They identify algebraically with $\Diff_c(U)$ and $\Vect_c(U)$. Let $D$ be the double of $M$ and $V$ the interior of its second half. Choose a section $s_D$ of $Y_D$, and let $\mathcal S_\partial(M)$ be the sections that coincide with $s_D|_M$ near the boundary. Extension by $s_D$ gives a natural comparison
\[
 \mathcal S_\partial(M)\longrightarrow
 \operatorname{hofib}_{s_D|_V}(\mathcal S(D)\to\mathcal S(V)).
\]
For this comparison one may first fix a collar and use the homotopy extension property for sections. One would need to justify passage to the union over collars in the chosen compact-support topology. The group $G=\Diff_c(U)$ acts on $D$ by extension by the identity and trivially on $V$. If the comparison is established with these actions, Eilenberg--Moore (\cite[Section~15]{FelixHalperinThomasRHT}) gives the expected augmented description of the section coefficient system on $BG$,
\[
 \mathscr L_{\mathrm{Sect},c}\simeq
 \mathscr L_{\mathrm{Sect},D}\otimes^{\mathbb L}_{\mathscr L_{\mathrm{Sect},V}}\underline{\bR},
\]
where the three local coefficient systems over $BG$ come from the corresponding section spaces, and the augmentation is evaluation at $s_D|_V$. The base section space is simply connected by the connectivity of $Y_n$.

Similarly, writing $A(N)=C^*_{\mathrm{GF}}(\Vect(N))$, one would like to show that the natural map
\[
 A(D)\otimes^{\mathbb L}_{A(V)}\bR\longrightarrow C^*_{\mathrm{GF}}(\Vect_c(U))
\]
induced by extension by zero and augmentation is a quasi-isomorphism. This is very likely to be true, and it would give the equivalence 
\[
 \mathscr L_{\mathrm{GF},c}\simeq
 \mathscr L_{\mathrm{GF},D}\otimes^{\mathbb L}_{\mathscr L_{\mathrm{GF},V}}\underline{\bR},
\]
and then one uses the equivalence of local coefficient systems for manifolds without boundary to conclude $ \mathscr L_{\mathrm{GF},c}\simeq  \mathscr L_{\mathrm{Sect},c}$. We do not pursue it here.
\end{rem}

\section{Stable continuous cohomology of \texorpdfstring{$\Diff_+(\Sigma_g)$}{Diff+(Sigma g)}}
\label{sec:stable-continuous-cohomology}

We now use \Cref{thm:main-zigzag} to identify the stable continuous
cohomology of diffeomorphism groups of surfaces. Let
\[
 B_{Y_2}:=Y_2\hcoker\bS^1,
 \qquad
 \theta_{Y_2}:B_{Y_2}\longrightarrow B\mathrm{SO}_2(\bR)
 \longrightarrow B\mathrm O_2(\bR),
\]
where $\bS^1=\mathrm{SO}_2(\bR)$ acts by restriction of the linear
group action on $Y_2$. Write $\mathrm{MT}\theta_{Y_2}$ for the Thom
spectrum of $-\theta_{Y_2}^*\gamma_2$, where $\gamma_2$ is the universal
$2$-plane bundle. Let $\mathcal M_{\theta_{Y_2}}(\Sigma_g)$ denote the
moduli space of surfaces of genus $g$ with this tangential structure
(\cite[Section~1.1]{randal2009resolutions}).

\begin{proof}[Proof of \Cref{stability}]
Fix the orientation of $\Sigma_g$. A $\theta_{Y_2}$-structure inducing
this orientation is a lift of the oriented tangent classifier through
$B_{Y_2}\to B\mathrm{SO}_2(\bR)$. Such lifts are sections of the
$Y_2$-bundle associated to the oriented orthonormal frame bundle.
Orthogonal reductions form a contractible space, so this gives the
section-space model $\mathcal S(\Sigma_g)$ naturally up to homotopy.
The stabilizer of the chosen orientation is
$\Diff_+(\Sigma_g)$, and the full diffeomorphism group
acts transitively on the two orientations. Hence
\[
 \mathcal M_{\theta_{Y_2}}(\Sigma_g)
 \simeq \mathcal S(\Sigma_g)\hcoker\Diff_+(\Sigma_g).
\]
By \Cref{thm:main-zigzag} for the open subgroup $\Diff_+(\Sigma_g)$,
it suffices to compute the real cohomology of this moduli space.

Let $F$ be a compact surface with a prescribed $\theta_{Y_2}$-structure
on its boundary. For each orientation of $F$ extending the boundary
orientation, the lift on the boundary extends over $F$, and any two
extensions are homotopic relative to the boundary. Indeed, the two
extension problems are over $F$ and $F\times[0,1]$, respectively,
and the fiber $Y_2$ is $4$-connected. Thus forgetting the lift
induces a bijection on components with the corresponding oriented
moduli space. These bijections commute with gluing surfaces, so the
stabilization maps on components are those for ordinary orientations.
By \cite[Definition~6.3 and Proposition~6.7]{randal2009resolutions},
$\theta_{Y_2}$ therefore stabilizes on components at genus zero.
Proposition~6.5 of the same paper gives $1$-triviality.

The Pontryagin--Thom map of the universal $\theta_{Y_2}$-structured
surface bundle (\cite{MR2506750}) is
\[
 \alpha_g:\mathcal M_{\theta_{Y_2}}(\Sigma_g)\longrightarrow
 \Omega^\infty_{[\Sigma_g]}\mathrm{MT}\theta_{Y_2},
\]
where $[\Sigma_g]$ denotes the component containing the image.
The preceding argument with empty boundary shows that the source
is connected, so its image lies in a single component of
$\Omega^\infty\mathrm{MT}\theta_{Y_2}$. The pulled-back universal $2$-plane bundle is oriented,
so the closed-surface case of
\cite[Theorem~12.1]{randal2009resolutions} applies to $\alpha_g$.
For genus-zero stabilization and $1$-triviality the range functions are
$F(g)=\lfloor(2g+1)/3\rfloor$ and $G(g)=\lfloor2g/3\rfloor$
(\cite[Definition~6.9 and Section~7.2]{randal2009resolutions}).
Consequently $\alpha_g$ induces an integral homology isomorphism for
\[
 d\leq\min\{G(g),F(g)-1\}=\left\lfloor\frac{2g-2}{3}\right\rfloor.
\]

The infinite loop space is grouplike, so translation by a point in the
inverse component identifies the target of $\alpha_g$ up to homotopy
with $\Omega^\infty_0\mathrm{MT}\theta_{Y_2}$. Passing to real
cohomology by the universal coefficient theorem now gives, in the
stated range,
\[
 H^d_{\mathrm{cts}}(\Diff_+(\Sigma_g);\bR)
 \cong H^d(\mathcal M_{\theta_{Y_2}}(\Sigma_g);\bR)
 \cong H^d(\Omega^\infty_0\mathrm{MT}\theta_{Y_2};\bR).
\]
The right-hand side is independent of $g$.
\end{proof}

\subsection{The stable calculation and the MMM classes}

The rational Thom isomorphism and the rational cohomology of the
basepoint component of an infinite loop space give
\[
 H^*(\Omega^\infty_0\mathrm{MT}\theta_{Y_2};\bR)
 \cong\operatorname{Sym}\bigl(H^{>2}(B_{Y_2};\bR)[-2]\bigr).
\]
Here $\operatorname{Sym}$ denotes the free graded-commutative algebra,
and a class of degree $k$ on $B_{Y_2}$ gives a generator of degree
$k-2$. We use \Cref{stability} to compute the underlying graded vector
space of continuous cohomology.

We first calculate the group in degree three. The inclusions
$\bS^1=\mathrm{SO}_2(\bR)\subset\mathrm{SU}(2)\subset U(2)$
give two bundles
\[
 B_{Y_2}
 \longrightarrow Y_2\hcoker\mathrm{SU}(2)
 \longrightarrow Y_2\hcoker U(2)
 \simeq \operatorname{sk}_4 BU(2),
\]
with fibers $\bS^2$ and $\bS^1$, respectively. The last equivalence
follows by taking the compact reduction of the defining principal
$\GL_2(\bC)$-bundle. The second bundle is the determinant circle
bundle, with Euler class $c_1$. The positive-dimensional Schubert
cells of $\operatorname{sk}_4 BU(2)$ lie in degrees two and four,
with cohomology bases $c_1$ and $c_1^2,c_2$, respectively.
The Gysin sequence therefore gives
\[
 H^1(Y_2\hcoker\mathrm{SU}(2);\bR)
 =
 H^3(Y_2\hcoker\mathrm{SU}(2);\bR)
 =0
\]
and an isomorphism
\[
 H^5(Y_2\hcoker\mathrm{SU}(2);\bR)
 \xrightarrow{\ \int_{\bS^1}\ }
 H^4(\operatorname{sk}_4 BU(2);\bR).
\]
In the usual transgression notation, the preimages of $c_1^2$ and
$c_2$ are $h_1c_1^2$ and $h_1c_2$. Indeed, $dh_1=c_1$ and
$h_1$ integrates to one on the determinant circle. The two products
are closed by truncation in degrees above four on
$\operatorname{sk}_4 BU(2)$.

Write $u\in H^2(B\bS^1;\bR)$ for the universal Euler class and
$e=p^*u$ for its pullback by the Borel projection
$p:B_{Y_2}\to B\bS^1$. On the $\bS^2$-fiber, $e$ is the Euler
class of the Hopf bundle
$\mathrm{SU}(2)\to\mathrm{SU}(2)/\mathrm{SO}_2(\bR)$.
Thus $1,e$ give a Leray--Hirsch basis over
$H^*(Y_2\hcoker\mathrm{SU}(2);\bR)$. In particular,
$H^3(B_{Y_2};\bR)=0$ and pullback identifies $H^5(B_{Y_2};\bR)$
with the two-dimensional group just computed. After the Thom shift,
the stable model has no generators in degree one, so every class in
degree three comes from degree five on $B_{Y_2}$. Thus
\Cref{stability} gives
$\dim_{\bR}H^3_{\mathrm{cts}}(\Diff_+(\Sigma_g);\bR)=2$
for $g\geq6$.

To identify a basis, take differentiable characteristic cocycles for
the two Godbillon--Vey classes
\cite[Section~3]{AccorneroCrainic2025Differentiable}.
Evaluate them on germs of surface diffeomorphisms and integrate the
component of bidegree $(3,2)$ over $\Sigma_g$. This gives continuous
group $3$-cocycles, since the characteristic forms depend smoothly
on jets and $\Sigma_g$ is closed. Their images in discrete group
cohomology are the fiber integrals of $h_1c_1^2$ and $h_1c_2$ on
the universal flat surface bundle. Bowden proved that these fiber
integrals are linearly independent
\cite{Bowden2012SurfaceHomology}. Hence their continuous lifts are
independent, and the dimension calculation gives
\[
 H^3_{\mathrm{cts}}(\Diff_+(\Sigma_g);\bR)
 =\bR\left\{\int_{\Sigma_g}h_1c_1^2,\;
             \int_{\Sigma_g}h_1c_2\right\}
 \qquad (g\geq6).
\]

\begin{rem}\label{betti}
ChatGPT computed the following stable Poincar\'e series from the
generator degrees $2,3,3,4,5,5$ in the shifted cohomology of $B_{Y_2}$.
We do not need this series for our results, but include it to
illustrate that the stable Betti numbers can be computed explicitly.
If $b_d^{\mathrm{cts}}$ denotes the stable dimension of
$H^d_{\mathrm{cts}}(\Diff_+(\Sigma_g);\bR)$, then
\[
 \sum_{d\geq0}b_d^{\mathrm{cts}}t^d
 =
 \frac{(1+t^3)^2(1+t^5)^2}{(1-t^2)(1-t^4)}.
\]
\end{rem}

\begin{proof}[Proof of \Cref{KM}]
The complexification of the universal oriented $2$-plane splits into
line bundles of weights $1$ and $-1$. Hence the pullback of $c_2$
from $\operatorname{sk}_4 BU(2)$ to $B_{Y_2}$ is $-e^2$.
The Gysin sequence identifies
\[
 H^4(Y_2\hcoker\mathrm{SU}(2);\bR)
 \cong
 H^4(\operatorname{sk}_4 BU(2);\bR)/\bR\{c_1^2\},
\]
which is generated by $c_2$. The Leray--Hirsch basis $1,e$
therefore gives $e^2\neq0$ and $e^3\neq0$, while $e^4=0$
since $c_2^2=0$ on $\operatorname{sk}_4 BU(2)$.

By \Cref{thm:main-zigzag}, \Cref{prop:comparison-maps} and compatibility
with the Borel projection, the comparison map from
$H^*(\BDiff_+(\Sigma_g);\bR)$ is identified with pullback along
the forgetful map of moduli spaces of tangential structures.
Under this identification, the MMM class $\kappa_i$ is fiber
integration of $p^*(u^{i+1})$ along the universal surface bundle.
Thus $p^*(u^4)=0$ implies $\kappa_i=0$ for $i>2$ for every genus.
This is the continuous analogue of the Bott vanishing used by
Morita \cite{morita1987characteristic}.

In the stable range, naturality of the Pontryagin--Thom maps of
\cite[Theorem~12.1]{randal2009resolutions} identifies the forgetful
map with the map of infinite loop spaces induced by
$\mathrm{MT}\theta_{Y_2}\to\mathrm{MTSO}(2)$. On real cohomology,
this is the map of graded-commutative symmetric algebras induced
on generators by
\[
 H^{>2}(B\mathrm{SO}_2(\bR);\bR)[-2]
 \xrightarrow{p^*} H^{>2}(B_{Y_2};\bR)[-2].
\]
By the Thom isomorphism and cohomology suspension, the generators
$u^{i+1}$ give the MMM classes $\kappa_i$. The calculation of the
powers of $e$ above shows that their images vanish for $i>2$,
whereas the images of $u^2,u^3$ are nonzero generators in degrees
two and four. Since these generate a polynomial subalgebra in the
cohomology of the stable infinite loop space, the kernel of the
stable forgetful pullback is exactly $(\kappa_3,\kappa_4,\ldots)$.
Naturality of the stable comparison gives the same kernel in
degrees $d\leq(2g-2)/3$. This argument uses only the additive
isomorphism of \Cref{thm:main-zigzag} and its compatibility with
the comparison map, not a multiplicative refinement of that theorem.
\end{proof}

As discussed in the introduction, this does not answer the original
question of Kotschick and Morita
\cite[Problem~4]{kotschick2005signatures}, since we do not know
whether the comparison from continuous to ordinary group cohomology
is injective in degree four. In analogy with the finite-dimensional
case, it is natural to ask the following more general question.

\begin{quest}
For which closed manifolds $M$ is the natural map
\[
 H^*_{\mathrm{cts}}(\Diff(M);\bR)
 \longrightarrow H^*(\BdDiff(M);\bR)
\]
injective in all degrees?
\end{quest}

\begin{rem}\label{losik}
An earlier version of this paper contained a subsection intended
to simplify the fiber-integration argument in Losik's nonvanishing
theorem \cite{MR2722803}. In checking this argument, ChatGPT found
a counterexample to the injectivity of the forgetful map
\[
 H^m_{\mathrm{GF}}(W_n;\mathrm{O}_n(\bR))
 \longrightarrow H^m_{\mathrm{GF}}(W_n)
\]
for $m>2n$, asserted in \cite[Remark~4.7]{MR2722803}.
Indeed, for $n=4$, the relative cocycle $h_3c_2^2$ represents
a nonzero class of degree $13$, whereas in the absolute
truncated Weil algebra we have
\[
 d(h_2h_3c_2)=h_3c_2^2.
\]
ChatGPT also found a counterexample to
\cite[Corollary~4.11]{MR2722803} itself. Indeed, if $M$ is a closed
oriented real-hyperbolic $4$-manifold, the class
$[h_3c_2^2]=[h_3c_2][c_2]$ maps to zero under the fiber-integration
map to $H^9_{\mathrm{cts}}(\Diff_+(M);\bR)$. This is an interesting example but not quite relevant for the paper to be included with details. Briefly, it follows from
the vanishing of the first Pontryagin class of the vertical
tangent bundle of the universal $M$-bundle, by Mostow rigidity
and the vertical tangent bundle rigidity theorem of Bustamante,
Farrell, and Jiang \cite[Theorem~B]{BFJ16}.
This suggests the following question.
\begin{quest}
Let $M$ be a closed oriented $n$-manifold. Can one determine
the kernel of the fiber-integration map
\[
 H^m_{\mathrm{GF}}(W_n;\mathrm{O}_n(\bR))
 \longrightarrow H^{m-n}_{\mathrm{cts}}(\Diff_+(M);\bR),
 \qquad m>2n,
\]
using the section-space model of \Cref{thm:main-zigzag}?
In particular, is it precisely the kernel of the natural map
\[
 H^m(Y_n\hcoker\mathrm{O}_n(\bR);\bR)
 \longrightarrow H^m(Y_M\hcoker\Diff_+(M);\bR)?
\]
\end{quest}
\end{rem}
\section{Homeomorphism groups}
\label{subsec:homeomorphism-van-est}

The Brown--Szczarba formulation of van Est admits a topological
extension under hypotheses different from \Cref{hyp}. Let $G$ be a
locally contractible metrizable topological group, and put
\[
 S_qG=C(\Delta^q,G),\qquad
 \Gamma_q=(S_qG)^\delta,\qquad
 X_\bullet=S_\bullet G/G,
\]
where $S_qG$ has the compact-open topology and the quotient is by
constant right multiplication. The construction above gives an
$\infty$-local coefficient system $\mathscr L_{\mathrm{BS}}$ over $BG$ with
fiber $\Omega^*_{\mathrm{cts}}(X_\bullet)$.

\begin{prop}\label{prop:topological-van-est}
There is a natural equivalence of underlying cochain complexes
\[
 R\Gamma(BG;\mathscr L_{\mathrm{BS}})
 \simeq C^*_{\mathrm{cts}}(G;\bR).
\]
Consequently, there is a first-quadrant spectral sequence
\begin{equation}\label{eq:topological-van-est-ss}
 E_2^{p,q}
 =H^p\bigl(BG;\mathcal H^q(\mathscr L_{\mathrm{BS}})\bigr)
 \Longrightarrow H^{p+q}_{\mathrm{cts}}(G;\bR).
\end{equation}
\end{prop}

\begin{proof}
We first use a parameterized form of the continuous-singular
comparison. If $Z$ is locally contractible and metrizable and
$P$ is metrizable, then the inclusion
\[
  C(P\times S_\bullet Z,\mathbb R)
  \longrightarrow
  C(P\times(S_\bullet Z)^\delta,\mathbb R)
\]
is a quasi-isomorphism, with differential in the simplex
direction. Indeed, apply the sheaf argument of
\cite[Sections~2--3]{Frigerio2011} on $Z$ to the presheaves
\[
  U\longmapsto C(P\times S_qU,\mathbb R),
  \qquad
  U\longmapsto C(P\times(S_qU)^\delta,\mathbb R).
\]
Local contractions leave $P$ fixed, so their sheafifications
resolve the constant sheaf with stalk $C(P,\mathbb R)$.
Multiplication by continuous functions on $Z$, evaluated at
the first vertex, makes these sheaves fine. The comparison
with global sections of the sheafifications follows from
the same argument for locally zero cochains and the same
extension argument: subdivision leaves $P$ fixed, and
Tietze extension applies on the metrizable spaces
$P\times S_qZ$.

Put
\[
  \mathcal E_\bullet
  =
  \operatorname{diag}
  \mathrm B_\bullet(*,\Gamma_\bullet,S_\bullet G),
  \qquad
  \mathcal B_\bullet=\mathcal E_\bullet/G.
\]
Applying the parameterized comparison with $Z=G$ and $P=G^r$,
taking products over the discrete $\Gamma$-coordinates, and
using Eilenberg--Zilber and the discrete bar contraction gives
a quasi-isomorphism
\[
  C(G^r,\mathbb R)
  \longrightarrow
  C(G^r\times\mathcal E_\bullet,\mathbb R).
\]

Using unnormalized cochains, consider the first-quadrant
double complex
\[
  D^{r,q}
  =
  C(G^{r+1}\times\mathcal E_q,\mathbb R)^G,
\]
where $G$ acts diagonally on the right. The horizontal
differential is alternating deletion of the $G$-coordinates,
and the vertical differential is induced by the simplicial
operators of $\mathcal E_\bullet$, with the usual
totalization signs. Normalizing the first $G$-coordinate
identifies
\[
  D^{r,*}
  \cong
  C(G^r\times\mathcal E_\bullet,\mathbb R).
\]
The preceding quasi-isomorphism therefore shows that the
vertical spectral sequence makes the augmentation
\[
  C_{\mathrm{cts}}^*(G;\mathbb R)
  \longrightarrow \operatorname{Tot}D
\]
a quasi-isomorphism.

For the horizontal computation, write
$e=(\gamma_1,\ldots,\gamma_q;f)\in\mathcal E_q$ and set
$t_q(e)=f(v_q)$. This map is continuous and right
$G$-equivariant. Insertion of $t_q(e)$ gives the contraction
\[
  (hu)(g_0,\ldots,g_{r-1},e)
  =
  u(t_q(e),g_0,\ldots,g_{r-1},e)
\]
of the augmented horizontal complex onto
$C(\mathcal E_q/G,\mathbb R)$. In degree zero, the formula
is $(hu)(e)=u(t_q(e),e)$, which descends to
$\mathcal E_q/G$. Thus the horizontal spectral sequence
makes the other augmentation
\[
  C_{\mathrm{cts}}^*(\mathcal B_\bullet;\mathbb R)
  \longrightarrow \operatorname{Tot}D
\]
a quasi-isomorphism.

Finally, Proposition~4.1 identifies
$R\Gamma(BG;\mathscr L_{\mathrm{BS}})$ with
$C_{\mathrm{cts}}^*(\mathcal B_\bullet;\mathbb R)$.
The two augmentations above prove the asserted equivalence,
and the hypercohomology spectral sequence gives the stated
spectral sequence.
\end{proof}

Now let $M$ be a closed topological manifold and let
$G=\Homeo(M)$ with the compact-open topology. This group is
metrizable and locally contractible \cite{EdwardsKirby1971}, so
\Cref{prop:topological-van-est} applies. Moreover, topological
Mather--Thurston \cite[Theorem~2.5]{McDuff1980} says that
\[
 f:BG^\delta\longrightarrow BG
\]
is acyclic. Degreewise discretization
$X_\bullet^\delta\to X_\bullet$ induces a unit-preserving map
$\rho:\mathscr L_{\mathrm{BS}}\to\mathscr L_\delta$, where
$\mathscr L_\delta$ has fiber the real cochains of
$\operatorname{hofib}(f)$. Acyclicity therefore makes the unit
$\underline{\bR}\to\mathscr L_\delta$ an equivalence. Consequently,
the unit of $\mathscr L_{\mathrm{BS}}$ admits a retraction and,
on underlying local systems of complexes,
\[
 \mathscr L_{\mathrm{BS}}
 \simeq\underline{\bR}\oplus\mathscr K,
 \qquad \mathcal H^0(\mathscr K)=0.
\]
Thus the bottom row of \eqref{eq:topological-van-est-ss} is a
direct summand of the spectral sequence:
\[
 E_r^{p,0}=H^p(BG;\bR)\qquad(r\geq2),
\]
and every differential landing in that row vanishes. On the
abutment, the maps
\[
 H^*(BG;\bR)\xrightarrow{\alpha}
 H^*_{\mathrm{cts}}(G;\bR)\xrightarrow{\beta}
 H^*(BG^\delta;\bR)
\]
have composite $f^*$. Hence $\alpha$ is split injective and the
continuous-to-discrete comparison $\beta$ is split surjective.
This leads to the following question.

\begin{quest}[Continuous Mather--Thurston]
\label{quest:continuous-mather-thurston}
For every closed topological manifold $M$, is the comparison
\[
 H^*_{\mathrm{cts}}(\Homeo(M);\bR)
 \longrightarrow H^*(\Homeo(M)^\delta;\bR)
\]
an isomorphism in all degrees? Equivalently, is the natural map
$H^*(B\Homeo(M);\bR)\to H^*_{\mathrm{cts}}(\Homeo(M);\bR)$
an isomorphism?
\end{quest}
\bibliographystyle{amsalpha}
\bibliography{references}
\end{document}